\documentclass[12pt]{amsart}
\usepackage{iftex}
\ifPDFTeX
  \usepackage{cmap}
  \usepackage[T1]{fontenc}
  \usepackage{lmodern}
  \usepackage[utf8]{inputenc}
\else
  \usepackage[no-math]{fontspec}
  \IfFontExistsTF{cmunrm.otf}
    {\setmainfont{cmunrm.otf}[BoldFont=cmunbx.otf,ItalicFont=cmunti.otf,BoldItalicFont=cmunbi.otf]}
    {\setmainfont{CMU Serif}}
\fi
\usepackage[english]{babel}
\usepackage{amsmath,amssymb,amsthm,mathtools}
\usepackage{microtype}
\usepackage{mathrsfs}
\usepackage[a4paper,textwidth=16cm,textheight=676pt,centering]{geometry}
\usepackage{needspace}
\usepackage[final]{hyperref}
\hypersetup{
 unicode=true,colorlinks=true,linkcolor=blue,citecolor=blue,urlcolor=blue,
 pdftitle={Wolfart's problem and algebraic relations among solutions of second-order linear differential equations},
 pdfauthor={Vladimir Shemyakov},
 pdfsubject={Algebraic relations, monodromy, and Wolfart's problem}}
\numberwithin{equation}{section}

\newtheorem{theorem}{Theorem}[section]
\newtheorem{lemma}[theorem]{Lemma}
\newtheorem{proposition}[theorem]{Proposition}
\newtheorem{corollary}[theorem]{Corollary}
\newtheorem*{externaltheorem}{Theorem}
\theoremstyle{remark}
\newtheorem{remark}[theorem]{Remark}

\allowdisplaybreaks[1]
\makeatletter
\renewenvironment{abstract}{%
  \global\setbox\abstractbox=\vtop\bgroup
  \normalfont\Small
  \list{}{\labelwidth\z@
    \leftmargin3pc \rightmargin\leftmargin
    \listparindent\normalparindent \itemindent\z@
    \parsep\z@ \@plus\p@
    }%
  \item\relax
  {\centering\scshape\abstractname\par}%
  \nobreak\smallskip\noindent\ignorespaces
}{%
  \endlist\egroup
  \ifx\@setabstract\relax\@setabstracta\fi
}
\renewcommand{\@settitle}{\begin{center}%
  \baselineskip14\p@\relax
  \bfseries\@title
  \end{center}}
\makeatother

\title[Algebraic relations and Wolfart's problem]
{Wolfart's problem and algebraic relations among solutions of second-order linear differential equations}
\author[V.~V.~Shemyakov]{Vladimir Shemyakov}
\address{\normalfont University of Notre Dame, Notre Dame, Indiana, USA}
\email{vladimir.v.shemyakov@gmail.com}
\date{}

\begin{document}

\begin{abstract}
We solve Wolfart's problem on algebraic relations over
$K=\overline{\mathbb C(z)}$ among Gauss hypergeometric functions with
rational parameters in the case without changes of variable.
For each positive integer $N$, we give exact formulas for the transcendence
degree of the field generated by the standard germs with parameter
denominators dividing $N$ and for that of the field generated by all their
analytic continuations. For the standard germs this degree is
$\frac38N^3+\frac38N^2+O(N)$ as $N\to\infty$.
The ideal of relations is generated by affine linear polynomials and Wronskian quadrics.
The proof uses a structure theorem for arbitrary families of solutions of
linear differential equations of order at most two whose differential Galois
groups are isomorphic to $1$, $\mathbb G_a$, or $\mathrm{SL}_2$.
If the solutions span a finite-dimensional $K$-vector space, the algebra they
generate is isomorphic to $K[\mathbb A^d\times\mathrm{SL}_2^q]$ for some
nonnegative integers $d$ and $q$. The degree bound of two for generators of
the ideal is sharp. Globally nilpotent equations and $G$-operators both
satisfy the group hypothesis in orders one and two.
\end{abstract}
\maketitle

\section{Introduction and main results}\label{sec:main}

Wolfart \cite[Problem~6, p.~434]{Wolfart2007} asked for the transcendence degree
and all algebraic relations among Gauss hypergeometric functions whose rational
parameters have denominators dividing a fixed positive integer. The base field
in his question is the field $K=\overline{\mathbb C(z)}$ of all algebraic functions.
Wolfart cited contiguity relations and algebraic Gauss functions as examples,
and proposed allowing rational changes of variable to include Kummer's transformations
and transformations of higher degree. Duque Franco \cite[p.~223]{Duque2022}
listed the problem as open. We solve the problem without changes of variable.
The original question leaves the choice of branches unspecified, so we consider
both the standard germs and the family of all their analytic continuations.

Fix $z_*\in(0,1)$. Let $\mathscr M_{z_*}$ be the field of meromorphic germs
at $z_*$ and let $\Omega$ be its algebraic closure. We identify $K$ with the
algebraic closure of $\mathbb C(z)$ in $\Omega$.
The derivation $\partial=d/dz$ extends uniquely to $\Omega$.
The field of constants of $\Omega$ is $\mathbb C$, since the constants of an algebraic
differential field extension are algebraic over the original constant field.
For a family $\mathscr F=(f_i)_{i\in\mathcal I}$ put
$K[\mathscr F]=K[f_i:i\in\mathcal I]$,
$K(\mathscr F)=\operatorname{Frac}K[\mathscr F]$, and
\[
 I_{\mathscr F}=\ker\bigl(K[X_i:i\in\mathcal I]\longrightarrow
 K[\mathscr F],\ X_i\longmapsto f_i\bigr),\qquad
 t(\mathscr F)=\dim_K((K+\operatorname{span}_K\mathscr F)/K).
\]
By a relation among functions we mean an algebraic relation over $K$,
that is, an element of $I_{\mathscr F}$. Differential polynomial relations
are also considered in Remark~\ref{rem:differential}.

Fix an integer $N\ge1$ and consider the series
\begin{equation}\label{eq:gauss-series}
 F(a,b;c;z)={}_2F_1(a,b;c;z)=
 \sum_{n=0}^{\infty}\frac{(a)_n(b)_n}{(c)_n n!}z^n,
 \quad a,b,c\in N^{-1}\mathbb Z,\quad c\notin\mathbb Z_{\le0}.
\end{equation}
Here $(a)_n=a(a+1)\cdots(a+n-1)$ and $(a)_0=1$.
We call the germs at zero of the series~\eqref{eq:gauss-series} the
\emph{standard germs} and identify them with their continuations to $z_*$
along $(0,1)$. Denote this family by $\mathscr F_N^0$,
the $K$-algebra it generates by $\mathscr A_N^0$, and its field of fractions
by $\mathscr H_N^0$. We identify coincident germs. Indexing the family by
parameter triples would add only the linear relations identifying equal germs.
We take rational powers of $z$ and $1-z$ to be positive on $(0,1)$.

Put
\begin{equation}\label{eq:d-r-zero}
 d_N=N^2-N+1,\qquad r_0(N)=\left\lfloor\frac{N^2}{4}\right\rfloor,
\end{equation}
\begin{equation}\label{eq:burnside-number}
 \mathfrak B(N)=\begin{cases}
 (N-1)^3/8,&N\ \text{odd},\\
 (N-2)(N^2-N+4)/8,&N\ \text{even}.
 \end{cases}
\end{equation}
Write $\mathbf1_E$ for the indicator of a condition $E$, and define
\begin{equation}\label{eq:finite-correction}
 \begin{split}
 s(N)={}&3\left\lfloor\frac N4\right\rfloor\mathbf1_{2\mid N}
 -2\mathbf1_{4\mid N}+\mathbf1_{6\mid N}+2\mathbf1_{10\mid N}\\
 &+6(\mathbf1_{12\mid N}+\mathbf1_{15\mid N}
       +\mathbf1_{20\mid N}+\mathbf1_{24\mid N})\\
 &+12(\mathbf1_{30\mid N}+\mathbf1_{60\mid N}),\qquad
 r_1(N)=\mathfrak B(N)-s(N).
 \end{split}
\end{equation}

Let
\begin{equation}\label{eq:primitive-functions}
 I_{ij}(z)=\int_0^z t^{i/N-1}(1-t)^{j/N-1}\,dt
 \quad(1\le i<N,\ 0\le j<N),\qquad J=-\log(1-z),
\end{equation}
where the integral is initially taken along the segment $[0,z]$ for $0<z<1$.
For $N=1$ the family of integrals $I_{ij}$ is empty.

Consider the Gauss equations
\[
 z(1-z)y''+[c-(a+b+1)z]y'-ab\,y=0
\]
with parameters in $N^{-1}\mathbb Z$ and irreducible monodromy, that is,
with $a,b,c-a,c-b\notin\mathbb Z$.
Two such equations belong to the same \emph{marked projective class}
if their projective monodromy representations of
$\pi_1(\mathbb P^1\setminus\{0,1,\infty\},z_*)$ are conjugate,
with the points $0,1,\infty$ individually marked.
Let $\Lambda_0$ and $\Lambda_1$ be the sets of classes with infinite
monodromy for which $c\in\mathbb Z$ and $c\notin\mathbb Z$, respectively.
The condition $c\in\mathbb Z$ means that the two eigenvalues of the local
monodromy at zero coincide, and hence depends only on the class.
For each $\lambda\in\Lambda_0$ choose a representative
$(a_\lambda,b_\lambda;1)$ and put $f_\lambda=F(a_\lambda,b_\lambda;1;z)$.
For each $\kappa\in\Lambda_1$ choose a representative
$(a_\kappa,b_\kappa;c_\kappa)$ with $0<c_\kappa<1$ and put
\begin{equation}\label{ir:fg}
 \begin{split}
 f_\kappa&=F(a_\kappa,b_\kappa;c_\kappa;z),\\
 g_\kappa&=z^{1-c_\kappa}
 F(a_\kappa-c_\kappa+1,b_\kappa-c_\kappa+1;2-c_\kappa;z).
 \end{split}
\end{equation}
Let $\mathscr G_N$ denote the family of functions
\[
 J,\ I_{ij},\quad f_\lambda,f'_\lambda\ (\lambda\in\Lambda_0),
 \quad f_\kappa,g_\kappa,f'_\kappa,g'_\kappa\ (\kappa\in\Lambda_1).
\]
The number $d_N$ counts the primitives in~\eqref{eq:primitive-functions}.
The numbers $r_0(N)$ and $\mathfrak B(N)$ count the marked projective
classes of irreducible equations with $c\in\mathbb Z$ and $c\notin\mathbb Z$,
respectively, and $s(N)$ counts the classes with finite monodromy.
These counts are established in the proof of the following theorem.

\begin{theorem}\label{thm:structure}
For every $N\ge1$ we have $|\Lambda_0|=r_0(N)$ and $|\Lambda_1|=r_1(N)$.
\begin{enumerate}
\item[\textup{(i)}]
The family $\mathscr G_N$ generates $\mathscr A_N^0$, and
\begin{equation}\label{eq:main-presentation}
 \mathscr A_N^0=K[\mathscr G_N]\simeq
 K[\mathbb A^{d_N+2r_0(N)}\times\mathrm{SL}_2^{r_1(N)}].
\end{equation}
The ideal $I_{\mathscr G_N}$ is generated by the polynomials obtained by
replacing the elements of $\mathscr G_N$ with indeterminates in the Wronskian
relations
\begin{equation}\label{ir:wronskian}
 f_\kappa g'_\kappa-f'_\kappa g_\kappa
 =W_\kappa:=(1-c_\kappa)z^{-c_\kappa}
       (1-z)^{c_\kappa-a_\kappa-b_\kappa-1},
 \qquad\kappa\in\Lambda_1.
\end{equation}

\item[\textup{(ii)}]
Each standard germ is an affine linear expression over $K$ in the elements
of $\mathscr G_N$, and each element of $\mathscr G_N$ is a $K$-linear
combination of standard germs. The standard germs of equations in classes with finite
monodromy belong to~$K$.

\item[\textup{(iii)}]
Put $\mathscr P_N=K[X_y:y\in\mathscr F_N^0]$ and let $\mathscr P_{N,\le1}$
denote its subspace of polynomials of degree at most one.
For each $\kappa\in\Lambda_1$ write $(a,b;c)=(a_\kappa,b_\kappa;c_\kappa)$
and denote four of the original standard germs by
\[
 \begin{aligned}
 F&=F(a,b;c;z),& F_1&=F(a+1,b+1;c+1;z),\\
 \widehat F&=F(a-c+1,b-c+1;2-c;z),&
 \widehat F_1&=F(a-c+2,b-c+2;3-c;z).
 \end{aligned}
\]
Set
\begin{equation}\label{eq:four-gauss}
 \begin{split}
 Q_\kappa={}&(1-c)X_FX_{\widehat F}
 +\frac{(a-c+1)(b-c+1)}{2-c}\,zX_FX_{\widehat F_1}\\
 &-\frac{ab}{c}\,zX_{F_1}X_{\widehat F}
 -(1-c)(1-z)^{c-a-b-1}.
 \end{split}
\end{equation}
Then
\begin{equation}\label{eq:wolfart-original-ideal}
 I_{\mathscr F_N^0}
 =\bigl(I_{\mathscr F_N^0}\cap\mathscr P_{N,\le1}\bigr)
  +(Q_\kappa:\kappa\in\Lambda_1).
\end{equation}
The first summand is the ideal generated by
$I_{\mathscr F_N^0}\cap\mathscr P_{N,\le1}$.

\item[\textup{(iv)}]
The field $\mathscr H_N^0$ is purely transcendental over $K$, and
\begin{equation}\label{eq:dimension}
 D_N:=\operatorname{trdeg}_K\mathscr H_N^0
 =d_N+2r_0(N)+3r_1(N).
\end{equation}

\item[\textup{(v)}]
Let $\mathscr A_N^{\mathrm{an}}$ be the $K$-algebra generated by the
germs at $z_*$ obtained by continuing the elements of $\mathscr F_N^0$ along
all loops in $\mathbb P^1\setminus\{0,1,\infty\}$ based at $z_*$. Then
\begin{equation}\label{eq:continuation-dimension}
 \mathscr A_N^{\mathrm{an}}\simeq
 K[\mathbb A^{d_N}\times\mathrm{SL}_2^{r_0(N)+r_1(N)}],\qquad
 \operatorname{trdeg}_K\operatorname{Frac}\mathscr A_N^{\mathrm{an}}
 =D_N+r_0(N).
\end{equation}
The field $\operatorname{Frac}\mathscr A_N^{\mathrm{an}}$ is also
purely transcendental over $K$.
\end{enumerate}
\end{theorem}

The differentiation formula \cite[(15.5.1)]{NIST}
\begin{equation}\label{eq:derivative}
 \frac{d}{dz}F(a,b;c;z)=\frac{ab}{c}F(a+1,b+1;c+1;z)
\end{equation}
remains valid under analytic continuation. It follows that
$\mathscr A_N^0$ and $\mathscr A_N^{\mathrm{an}}$ are stable under $\partial$.
The Wronskian identity~\eqref{ir:wronskian} is an algebraic relation
among functions. In the original variables it gives the polynomial~\eqref{eq:four-gauss}.
Proposition~\ref{prop:gauss-coefficient-field} gives an explicit choice
of the affine linear generators of the ideal.

For the full family $\mathscr F_N^0$ we can also describe the differential
relations explicitly. For each triple in~\eqref{eq:gauss-series}
put $y=F(a,b;c;z)$ and
$y_r=F(a+r,b+r;c+r;z)\in\mathscr F_N^0$ for $r\ge1$.
In the differential polynomial ring $K\{X_y:y\in\mathscr F_N^0\}$
(see Remark~\ref{rem:differential}), the ideal of relations is generated,
as an ordinary ideal, by $I_{\mathscr F_N^0}$
and the linear polynomials
\[
 X_y^{(r)}-\frac{(a)_r(b)_r}{(c)_r}X_{y_r},\qquad r\ge1,
\]
as the triple ranges over all admissible triples. Indeed, the identity
$y^{(r)}=(a)_r(b)_r(c)_r^{-1}y_r$ eliminates every variable corresponding
to a derivative. As a differential ideal it is generated by $I_{\mathscr F_N^0}$
and the displayed polynomials for $r=1$.
Differentiating and applying the same formula to the shifted triples
gives all the higher-order relations.

Since $s(N)=O(N)$, we obtain
\[
 D_N=\frac38N^3+\frac38N^2+O(N),\qquad
 D_N+r_0(N)=\frac38N^3+\frac58N^2+O(N).
\]

The function $\log z$ is transcendental over $\operatorname{Frac}\mathscr A_N^{\mathrm{an}}$
for every $N\ge1$ (Section~\ref{sec:extensions}), although it solves the
reducible Gauss equation with $(a,b;c)=(0,0;1)$. For $N=2$ the transcendence
degrees for the standard germs and for all their continuations are $5$ and
$6$, respectively. Explicit generators are given in the same section.

The degree bound refers to generators over $K$. Passing to $\mathbb C(z)$
preserves the transcendence degree, but the ideal is obtained by contraction,
which can increase the degrees of the generators for a given subfamily.
For example, Euler's transformation \cite[(15.8.1)]{NIST} gives
\[
 f_1=F(\tfrac13,\tfrac13;\tfrac12;z)
     =(1-z)^{-1/6}F(\tfrac16,\tfrac16;\tfrac12;z)
     =(1-z)^{-1/6}f_2.
\]
For this pair the ideals over $K$ and $\mathbb C(z)$ are, respectively,
\[
 (X_1-(1-z)^{-1/6}X_2),\qquad ((1-z)X_1^6-X_2^6).
\]
Indeed, the equation for $f_2$ is irreducible and its projective local
monodromy at infinity is nontrivial and unipotent. Hence $f_2$ is
transcendental over $K$ by Lemma~\ref{lem:gauss-groups} and
Proposition~\ref{prop:blocks}. The factor $(1-z)^{-1/6}$ has degree six
over $\mathbb C(z)$, since its sixth power has a simple pole at one.
For the full family $\mathscr F_N^0$, a field of definition for the
relations is given in Proposition~\ref{prop:gauss-coefficient-field}.

The proof rests on the following structure theorem. The differential Galois
group of the direct sum of the systems determines the relations among the primitives
and the entries of the fundamental matrices. The ranks of the selected
linear forms in the matrix entries then determine the algebra generated
by the solutions.

\Needspace{9\baselineskip}
\begin{theorem}\label{thm:general}
Let $K$ be an algebraically closed differential field of characteristic zero
with field of constants $\mathbb C$, let $L\supset K$ be a differential
field extension with no new constants, and let $\mathscr F=(f_i)_{i\in\mathcal I}$
be a family of elements of $L$. Suppose that each $f_i$ satisfies a first-
or second-order homogeneous linear differential equation over $K$ whose
differential Galois group is isomorphic to $1$, $\mathbb G_a$, or $\mathrm{SL}_2$.
Then $I_{\mathscr F}$ is generated by polynomials of degree at most two.

For $f_i\notin K$ let $M_i$ be the differential module of the minimal
annihilating operator of $f_i$. This operator has order two. For each
isomorphism class $\lambda$ among the modules $M_i$ with group
$\mathrm{SL}_2$, put
\[
 V_\lambda=\operatorname{span}_K
 \{f_i:f_i\notin K,\ [M_i]=\lambda\}.
\]
If $t=t(\mathscr F)<\infty$, then $q=\#\{\lambda:\dim_K V_\lambda=4\}$
is finite, $0\le4q\le t$, and
\begin{equation}\label{eq:general-ring}
 K[\mathscr F]\simeq K[\mathbb A^{t-4q}\times\mathrm{SL}_2^q],
 \qquad \operatorname{trdeg}_K K(\mathscr F)=t-q.
\end{equation}

Suppose that $t<\infty$. Let $f_{i_1},\ldots,f_{i_t}$ be any members
of $\mathscr F$ whose classes form a basis of
$(K+\operatorname{span}_K\mathscr F)/K$, and put $Z_\mu=X_{i_\mu}$.
For each $i\in\mathcal I$, write
\[
 f_i=\alpha_{i0}+\sum_{\mu=1}^t\alpha_{i\mu}f_{i_\mu},
 \qquad \alpha_{i0},\ldots,\alpha_{it}\in K.
\]
There exist quadrics $Q_1,\ldots,Q_q\in K[Z_1,\ldots,Z_t]$ such that
in $K[X_i:i\in\mathcal I]$ one has
\[
 I_{\mathscr F}=
 \bigl(X_i-\alpha_{i0}-\textstyle\sum_{\mu=1}^t\alpha_{i\mu}Z_\mu:
         i\in\mathcal I\bigr)+(Q_1,\ldots,Q_q).
\]
An invertible $K$-linear change of the variables $Z_1,\ldots,Z_t$ puts these
quadrics in the form
\begin{equation}\label{eq:normal-quadrics}
 x_{\nu,1}x_{\nu,4}-x_{\nu,2}x_{\nu,3}-1,
 \qquad 1\le\nu\le q,
\end{equation}
where the $4q$ entries of the quadruples $(x_{\nu,1},\ldots,x_{\nu,4})$,
$1\le\nu\le q$, are distinct new variables.
\end{theorem}

If $f_i\notin K$, every equation for $f_i$ as in the theorem
is minimal and has order two. A first-order operator annihilating $f_i$
would determine an invariant line in the solution space.
The group $\mathrm{SL}_2$ has no such line, and the groups $1$ and
$\mathbb G_a$ act trivially on any such line, which would give $f_i\in K$.
Thus the isomorphism class of $M_i$ is independent of the choice of equation.

When $t<\infty$, formula~\eqref{eq:rank-formula} computes $t$ and $q$
from any finite subfamily whose classes span $(K+\operatorname{span}_K\mathscr F)/K$.

The degree bound is sharp, as~\eqref{eq:sharp} shows. For the rest of the
introduction we again take $K=\overline{\mathbb C(z)}$.
Section~\ref{sec:arithmetic} establishes the group hypotheses for
globally nilpotent modules of rank at most two and for all $G$-operators
of order at most two.

\begin{corollary}\label{cor:pullback}
Let $a_i,b_i,c_i\in\mathbb Q$, with $c_i\notin\mathbb Z_{\le0}$,
and let $R_i(z)$ be nonconstant algebraic functions, $1\le i\le m$.
Choose analytic branches of these functions at a single point $z_0$ such
that $R_i(z_0)\notin\{0,1\}$ for every $i$.
Here $K=\overline{\mathbb C(z)}$ is realized, as above, in the algebraic
closure of the field of meromorphic germs at $z_0$.

For each $i$ choose a path $\gamma_i$ in $\mathbb P^1(\mathbb C)\setminus\{0,1,\infty\}$
from $z_*$ to $R_i(z_0)$, and let $F_i^{\gamma_i}$ denote the continuation
along this path of the standard germ ${}_2F_1(a_i,b_i;c_i;\cdot)$ at $z_*$.
For every such choice the germs $f_i(z)=F_i^{\gamma_i}(R_i(z))$ at $z_0$
satisfy the conclusions of Theorem~\ref{thm:general}.
\end{corollary}

The corollary leaves open the classification of changes of variable that
give isomorphic differential modules. Algebraic transformations of Gauss
functions are studied in \cite{Vidunas2009}. In the present paper we compare
the modules for the original argument~$z$.

The description of composita of Picard--Vessiot extensions goes back to
Kolchin \cite{Kolchin1968}. Related criteria are given by Gorelov
\cite[Lemma~6]{Gorelov2013}, \cite[Lemma~4]{Gorelov2021Independence}.
For a reductive unimodular group, Compoint's theorem
\cite[Proposition~4.1]{CompointSinger1999} describes the ideal of relations
among the entries of a fundamental matrix in terms of polynomial invariants.
Andr\'e \cite[Theorem~3.2.1]{Andre2014} studied differential subalgebras of
Picard--Vessiot rings. The algebra $K[\mathscr F]$ in Theorem~\ref{thm:general} need not be closed under
differentiation. Roques and Singer \cite[Proposition~4.3]{RoquesSinger2022}
showed that, for the standard representation of $\mathrm{SL}_n$, a holonomic
function algebraically dependent on a transcendental solution $f$ belongs
to $K[f]$. Theorem~\ref{thm:general} combines the classical group argument
with an analysis of the subalgebras generated by linear forms in the matrix entries
(Lemma~\ref{lem:projection} and Proposition~\ref{prop:blocks}).
For Wolfart's problem, the main contribution is the computation of these
ranks and the number of classes for every $N$.

Relations among fundamental matrices of hypergeometric equations are studied
in \cite{Gorelov2010,Gorelov2020}, and bilinear identities and their
variants with shifted parameters in \cite{BeukersJouhet2015,KarpZhang2026}.
A criterion for the algebraicity of individual generalized hypergeometric
series is given in \cite[Theorem~3.5]{FuernsinnYurkevich2024}.
Our result determines the ideal of relations for the entire Gauss family.
The example of Fres\'an, Lam, and Qin \cite{FLQ2025} illustrates how the structure
theorem applies beyond the hypergeometric representations studied in that paper.

Section~\ref{sec:general} proves the structure theorem.
Section~\ref{sec:gauss} classifies and counts the blocks for the Gauss family,
and Section~\ref{sec:arithmetic} gives the arithmetic application.
The proof of sharpness appears in Section~\ref{sec:extensions},
and arithmetic examples are given in Section~\ref{sec:applications}.
Section~\ref{sec:questions} concludes with open questions.
\section{Relations in systems of rank two}\label{sec:general}

Throughout this section, $K$ is an arbitrary algebraically closed field
of characteristic zero with derivation $\partial$ and field of constants
$\mathbb C$. We write $\partial K=\{h':h\in K\}$ and denote by $[a]$
the class of $a\in K$ in the $\mathbb C$-vector space $K/\partial K$.
For each finite family of equations, we choose a common Picard--Vessiot
extension containing the chosen solutions and fundamental matrices of the
corresponding systems. The field $K\langle f_i\rangle$ has field of constants
$\mathbb C$, so the direct sum of the systems has a Picard--Vessiot extension
over this field \cite[Proposition~1.20]{PutSinger2003}.
The subfield generated by the fundamental matrices over $K$ contains
all the $f_i$, since they are constant linear combinations of entries
of these matrices. It is the required extension
\cite[Proposition~1.22]{PutSinger2003}.
To the system $Y'=AY$, $A\in M_n(K)$, we associate the differential
module $(K^n,\partial-A)$.

We recall the facts from Picard--Vessiot theory that we shall use
\cite[Theorem~1.27, Corollary~1.30, Proposition~1.34]{PutSinger2003}.
Let $E/K$ be a Picard--Vessiot field with fundamental matrix
$Y\in\mathrm{GL}_n(E)$ and group $G=\operatorname{Aut}_\partial(E/K)$.
For each $\sigma\in G$ we have $\sigma(Y)=Yg_\sigma$ with
$g_\sigma\in\mathrm{GL}_n(\mathbb C)$. Moreover, $E^G=K$ and
$\operatorname{trdeg}_K E=\dim G$.
The group of a direct sum of modules projects onto the group of each summand.
Upon passage to the algebraic closure of the base field, the Galois group
is replaced by its identity component $G^\circ$. Thus all the groups
considered over $K$ are connected.

The following lemma expresses the Kolchin--Ostrowski criterion
\cite[\S2]{Kolchin1968}, \cite[\S7.2, p.~172]{RoquesSinger2022}
in terms of the algebra generated by primitives and the Galois group
of its field of fractions.
\begin{lemma}[Primitives]\label{lem:primitives}
Let $J_1,\ldots,J_l$ lie in a differential extension of $K$ with no
new constants, with $J_i'\in K$ for $1\le i\le l$. Let $r$ be
the dimension over $\mathbb C$ of the span of the classes $[J_i']$
in $K/\partial K$. Then $K[J_1,\ldots,J_l]$ is a polynomial
$K$-algebra in $r$ variables, and the Galois group of the
Picard--Vessiot extension $K(J_1,\ldots,J_l)/K$ is isomorphic to
$\mathbb G_a^r$. Each $J_i$ is an affine linear expression over $K$
in any $r$ of these primitives whose derivative classes form a basis
of the span of the $[J_i']$.
\end{lemma}

\begin{proof}
After renumbering, $[J_1'],\ldots,[J_r']$ form a basis, and the
remaining $J_i$ belong to $K+\sum_{j=1}^r\mathbb C J_j$.
The field $E=K(J_1,\ldots,J_r)$ is a Picard--Vessiot field, and its
group $G\subset\mathbb G_a^r$ acts on the $J_j$ by translations.
In characteristic zero the algebraic subgroups of $\mathbb G_a^r$ are
linear subspaces. If $G\ne\mathbb G_a^r$, some nontrivial
$\mathbb C$-linear combination of the $J_j$ would belong to $E^G=K$,
contrary to the independence of the $[J_j']$. Hence $G=\mathbb G_a^r$
and $\operatorname{trdeg}_K E=r$, as required.
\end{proof}

For an algebraic extension $L'/L$ of differential fields, the map
$L/\partial L\to L'/\partial L'$ is injective. Indeed, suppose that
$a=v'$ with $a\in L$ and $v\in L'$. Choose a finite intermediate
extension $L''/L$ containing $v$. Then
$a=(\operatorname{Tr}_{L''/L}v/[L'':L])'$. Thus exactness of a
differential can be tested over the original field.

The next lemma is the $\mathrm{SL}_2$ case of the Goursat--Kolchin--Ribet
criterion. See also \cite[Lemma~4]{Gorelov2021Independence}.
\begin{lemma}[Independent simple factors]\label{lem:product}
Let $M_1,\ldots,M_k$ be pairwise nonisomorphic differential modules of
rank two over $K$, each with group $\mathrm{SL}_2(\mathbb C)$.
Let $E/K$ be a Picard--Vessiot field for their direct sum. Then
$\operatorname{Gal}(E/K)=\mathrm{SL}_2^k$. Suppose that $J_1,\ldots,J_r$,
$r\ge0$, are primitives in a differential extension of $E$ with no new
constants, that they are algebraically independent over $K$, and that
$J_j'\in K$. Then the Picard--Vessiot extension $E(J_1,\ldots,J_r)/K$
has group $\mathbb G_a^r\times\mathrm{SL}_2^k$.
\end{lemma}

\begin{proof}
Choose systems $Y'=A_iY$ representing the $M_i$ and fundamental
matrices $Y_i\in\mathrm{GL}_2(E)$. The group
$G=\operatorname{Gal}(E/K)\subset\mathrm{SL}_2^k$ is connected and
projects onto each factor. If $G\ne\mathrm{SL}_2^k$, Goursat's lemma
for simple Lie algebras \cite[proof of Proposition~1.8.2]{Katz1990}
shows that the projection of $\operatorname{Lie}G$ onto some pair of
factors is the graph of an automorphism of $\mathfrak{sl}_2$. Every such
automorphism is inner. Since $G$ is connected, there exist $i\ne j$ and
$C\in\mathrm{GL}_2(\mathbb C)$ such that $g_iC=Cg_j$ for every
$(g_1,\ldots,g_k)\in G$. Hence $P=Y_iCY_j^{-1}$ lies in
$\mathrm{GL}_2(K)$ and satisfies $P'=A_iP-PA_j$. It defines an isomorphism
$M_i\simeq M_j$, a contradiction.

By Lemma~\ref{lem:primitives}, the group of $K(J_1,\ldots,J_r)$
is $\mathbb G_a^r$. Thus the group of $E(J_1,\ldots,J_r)/K$ is a
subdirect product of $\mathbb G_a^r$ and $\mathrm{SL}_2^k$. By Goursat's
lemma it is the direct product, since the abelian group $\mathbb G_a^r$
and the perfect group $\mathrm{SL}_2^k$ have no nontrivial common quotient.
\end{proof}

\begin{lemma}[Linear coordinates on a determinant hypersurface]\label{lem:projection}
Let $W\in K^\times$ and
$A=K[x_1,x_2,x_3,x_4]/(x_1x_4-x_2x_3-W)$. Let $r$ linear forms in
$x_1,\ldots,x_4$ be linearly independent over $K$. If $r\le3$,
their images in $A$ are algebraically independent. If $r=4$, their
images generate $A$ subject to a single quadratic relation.
\end{lemma}

\begin{proof}
Complete the linear forms to a system of coordinates $u_1,\ldots,u_4$.
In the new coordinates the defining equation is $Q(u)-W=0$, where $Q$
is a nondegenerate quadratic form. If $r<4$, it depends on at least
one variable $u_j$ with $j>r$. Every nonzero multiple of $Q-W$ has
positive degree in this variable, so $(Q-W)\cap K[u_1,\ldots,u_r]=0$.
If $r=4$, the change of coordinates is invertible.
\end{proof}

Consider a finite family $\mathscr F=(f_1,\ldots,f_m)$ of solutions of
first- or second-order homogeneous linear equations over $K$. Let $M_i$
be the module of the equation for $f_i$, and suppose that its Galois
group $G_i$ is isomorphic to one of $1$, $\mathbb G_a$, $\mathrm{SL}_2$.
We introduce the invariants that determine the algebra generated by
the chosen solutions.

If $G_i=1$, then $f_i$ belongs to $K$. If $G_i\simeq\mathbb G_a$,
the representation on the two-dimensional solution space is unipotent.
Choose a basis $u,v$ with $u\in K^\times$. Then $W=uv'-u'v\in K^\times$,
and $J=v/u$ satisfies $J'=W/u^2\in K$. Thus $f_i=a_i+b_iJ_i$
with $a_i,b_i\in K$ and $J_i'\in K$. Solutions with $b_i=0$ belong to $K$.
Put
\[
 \mathcal I_{\rm a}=\{i:G_i\simeq\mathbb G_a,\ b_i\ne0\},
 \qquad
 r_{\rm a}=\dim_{\mathbb C}\operatorname{span}_{\mathbb C}
 \{[J_i']:i\in\mathcal I_{\rm a}\}.
\]
We call $r_{\rm a}$ the \emph{additive rank} of the family.
Partition the modules with group $\mathrm{SL}_2$ into isomorphism
classes $\lambda\in\Lambda$ over $K$. For each class choose a
representative, a system $Y'=A_\lambda Y$ for it, and a fundamental
matrix $Y_\lambda$. Let $\mathcal I_\lambda$ be the set of indices
of the modules in this class. The corresponding functions have the
form $f_i=\ell_i(Y_\lambda)$, $i\in\mathcal I_\lambda$, where the
$\ell_i$ are $K$-linear forms in the four matrix entries. Put
\[
 r_\lambda=\dim_K\operatorname{span}_K
 \{\ell_i:i\in\mathcal I_\lambda\},\qquad 0\le r_\lambda\le4.
\]
We call the block corresponding to $\lambda$ \emph{full} if $r_\lambda=4$.
We allow $r_{\rm a}=0$ and $\Lambda$ empty, with empty sums equal to zero.

\begin{proposition}\label{prop:blocks}
With this notation, all the conclusions of Theorem~\ref{thm:general}
hold for $\mathscr F$. For $t=t(\mathscr F)$ we have
\begin{equation}\label{eq:rank-formula}
 \begin{split}
 t&=r_{\rm a}+\sum_\lambda r_\lambda,\qquad
 q=\#\{\lambda:r_\lambda=4\},\\
 \operatorname{trdeg}_K K(f_1,\ldots,f_m)
 &=t-q=r_{\rm a}+\sum_\lambda\min(r_\lambda,3).
 \end{split}
\end{equation}
\end{proposition}

\begin{proof}
If $b_i\ne0$, the primitive $J_i$ is an affine linear expression
in $f_i$ over $K$. Among the $J_i$, $i\in\mathcal I_{\rm a}$, choose
$J^{(1)},\ldots,J^{(r_{\rm a})}$ whose derivative classes form a basis
of the indicated subspace of $K/\partial K$. By Lemma~\ref{lem:primitives},
$K[f_i:i\in\mathcal I_{\rm a}]$ is the polynomial ring in these
$r_{\rm a}$ primitives.

If $i\in\mathcal I_\lambda$, a fundamental matrix of the companion
system for the equation satisfied by $f_i$ has the form $PY_\lambda C$,
where $P\in\mathrm{GL}_2(K)$ is a gauge matrix and
$C\in\mathrm{GL}_2(\mathbb C)$. This gives the asserted linear expression
for each $f_i$. By Lemma~\ref{lem:product}, the joint Galois group
of the independent primitives and the chosen fundamental matrices is
$\mathbb G_a^{r_{\rm a}}\times\mathrm{SL}_2^k$, where $k=|\Lambda|$.
Write $W_\lambda=\det Y_\lambda\in K^\times$.
Introduce indeterminates $T_1,\ldots,T_{r_{\rm a}}$ and $2\times2$
matrices $Z_\lambda$ of further independent indeterminates.
The substitutions $T_j\mapsto J^{(j)}$, $Z_\lambda\mapsto Y_\lambda$
define a surjective homomorphism
\begin{equation}\label{eq:ambient}
 K[T_1,\ldots,T_{r_{\rm a}},(Z_\lambda)_\lambda]
 / (\det Z_\lambda-W_\lambda)_\lambda
 \longrightarrow K[J^{(1)},\ldots,J^{(r_{\rm a})},(Y_\lambda)_\lambda].
\end{equation}
Multiplying one row of each $Z_\lambda$ by $W_\lambda^{-1}$ identifies
the ring on the left of \eqref{eq:ambient} with the coordinate ring of
$\mathbb A^{r_{\rm a}}\times\mathrm{SL}_2^k$. This is an integral domain
of dimension $r_{\rm a}+3k$. By the dimension formula for Picard--Vessiot
fields \cite[Corollary~1.30(3)]{PutSinger2003}, the fraction field of the
ring on the right has the same transcendence degree. Hence the kernel of
\eqref{eq:ambient} is zero.

In each matrix block choose a basis from among the forms $\ell_i$.
By Lemma~\ref{lem:projection}, the corresponding subalgebra is a
polynomial ring in $r_\lambda$ variables if $r_\lambda<4$ and is defined
by a single determinant relation if $r_\lambda=4$. Tensoring these
inclusions over $K$ preserves injectivity. Thus \eqref{eq:ambient}
identifies $K[\mathscr F]$ with the tensor product of these subalgebras
and the polynomial algebra of the additive part. Hence the relations
within the individual blocks generate the ideal of relations. In each
factor, $1$ and the chosen coordinates are linearly independent.
For a polynomial ring this follows from algebraic independence. For a
full block it follows because the ideal of the determinant quadric
contains no polynomial of degree one. Taking tensor products of bases
gives the same linear independence for the blocks taken together.
This proves \eqref{eq:rank-formula} and \eqref{eq:general-ring}.

Modulo $K$, the linear span of the original functions is the direct sum
of the additive part and the spaces $V_\lambda$. Each original function
outside $K$ belongs, modulo $K$, to one of these summands. Hence any
basis chosen from among the original functions splits into bases of
the summands. The remaining variables can be eliminated by affine linear
relations. In a full block the inverse linear change recovers
$\det Y_\lambda=W_\lambda$, and normalizing one row gives
\eqref{eq:normal-quadrics}. This describes the ideal in the original
variables.
\end{proof}

\begin{corollary}\label{cor:finite-span}
Let $\mathscr F=(f_i)_{i\in\mathcal I}$ be any family satisfying the
group hypotheses of Proposition~\ref{prop:blocks}. Put
$\mathcal R=K[X_i:i\in\mathcal I]$ and
$\mathcal L=I_{\mathscr F}\cap\mathcal R_{\le1}$, where the subscript
$\le n$ denotes total degree at most $n$. Then
$I_{\mathscr F}=(I_{\mathscr F}\cap\mathcal R_{\le2})$.
If $t=t(\mathscr F)<\infty$, then
$\mathcal R/(\mathcal L)\simeq K[Z_1,\ldots,Z_t]$. After a linear
change of coordinates, the image of the ideal in this quotient is
generated by $q=t-\operatorname{trdeg}_K K(\mathscr F)\in\mathbb Z_{\ge0}$
determinant quadrics of the form~\eqref{eq:normal-quadrics}.
\end{corollary}

\begin{proof}
Each relation involves only finitely many variables, so the first
assertion follows from Proposition~\ref{prop:blocks}. If $t<\infty$,
choose $t$ original functions whose classes form a basis modulo $K$.
Eliminating the other variables by the relations in $\mathcal L$ gives
the stated isomorphism with a polynomial ring. Applying
Proposition~\ref{prop:blocks} to the chosen functions gives the remaining
quadrics and the formula for $q$.
\end{proof}

Proposition~\ref{prop:blocks} and Corollary~\ref{cor:finite-span}
prove Theorem~\ref{thm:general}.

\begin{remark}\label{rem:linear}
For any three functions in Proposition~\ref{prop:blocks}, algebraic
dependence is equivalent to affine linear dependence. Indeed, for a
subfamily of $m\le3$ functions we have $4q\le t\le m\le3$. Thus $q=0$,
and the transcendence degree equals $t$ by~\eqref{eq:rank-formula}.
Dependence is equivalent to $t<m$, which is precisely affine linear
dependence. For two transcendental functions this amounts to
$f_2=af_1+b$ with $a\in K^\times$ and $b\in K$. If both functions
belong to the same $\mathrm{SL}_2$ block, then $b=0$ by the linear
independence of $1$ and the coordinates of a determinant block.
\end{remark}

\begin{remark}\label{rem:differential}
Under the hypotheses of Theorem~\ref{thm:general}, the ideal of
differential polynomial relations
\[
 \mathcal J_{\mathscr F}
 =\ker\bigl(K\{X_i:i\in\mathcal I\}\longrightarrow L,
                 \ X_i\longmapsto f_i\bigr)
\]
is generated as an ordinary ideal by polynomials of total degree at
most two. Here
$K\{X_i:i\in\mathcal I\}=K[X_i^{(r)}:i\in\mathcal I,\ r\ge0]$,
with each variable $X_i^{(r)}$ of degree one.

We first verify that $\mathscr F^{[1]}=(f_i,f_i')_{i\in\mathcal I}$
satisfies the hypotheses of the theorem. Let $V$ be the solution space
of one of the original equations in its Picard--Vessiot field, and let
$G$ be its Galois group. The map $\partial:V\to\partial V$ is
$G$-equivariant with kernel $V\cap\mathbb C$. If $\partial V\ne0$, the
unique monic operator of order $\dim_{\mathbb C}\partial V$ annihilating
$\partial V$ is $G$-invariant and hence defined over $K$. Its Galois
group is the image of $G$ in $\mathrm{GL}(\partial V)$. If $G=1$ or
$\mathbb G_a$, this image is $1$ or $\mathbb G_a$. If
$G\simeq\mathrm{SL}_2$, the two-dimensional representation on $V$
is irreducible, so $V\cap\mathbb C=0$ and the image is isomorphic
to $G$. If $\partial V=0$, we use the equation $y'=0$.

Choose $p_i,q_i\in K$ such that $f_i''=p_if_i+q_if_i'$. For a
first-order equation this is possible by differentiation. Then for each
$r\ge2$ there exist $p_{ir},q_{ir}\in K$ such that
$f_i^{(r)}=p_{ir}f_i+q_{ir}f_i'$.
Write $I_{\mathscr F^{[1]}}\subset K[X_i,X_i':i\in\mathcal I]$ for the
ideal of algebraic relations among the functions in $\mathscr F^{[1]}$.
Successively eliminating the variables $X_i^{(r)}$, $r\ge2$, gives
the equality of ordinary ideals
\[
 \mathcal J_{\mathscr F}
 =\bigl(I_{\mathscr F^{[1]}},\ X_i^{(r)}-p_{ir}X_i-q_{ir}X_i':
                      i\in\mathcal I,\ r\ge2\bigr).
\]
By Theorem~\ref{thm:general}, $I_{\mathscr F^{[1]}}$ is generated by polynomials of
degree at most two, which proves the assertion. As a differential ideal,
$\mathcal J_{\mathscr F}$ is generated by $I_{\mathscr F^{[1]}}$
and the polynomials $X_i''-p_iX_i-q_iX_i'$. If $\mathcal I$ is finite,
this gives a finite set of differential generators of total degree at
most two and order at most two. In the description as an ordinary ideal,
the orders of the linear relations are unbounded.
\end{remark}

\section{Wolfart's problem}
\label{sec:gauss}

In this and the following sections $K=\overline{\mathbb C(z)}$.
The possible singular points $0,1,\infty$ of the Gauss equation are
regular, with respective pairs of local exponents
$(0,1-c)$, $(0,c-a-b)$, $(a,b)$ \cite[\S15.10]{NIST}.
By the classical reducibility criterion \cite[Theorem~2.2(1)]{Vidunas2007},
the monodromy of the equation is reducible if and only if at least one
of the numbers
\begin{equation}\label{eq:reducibility}
 a,\ b,\ c-a,\ c-b
\end{equation}
is an integer. For the Wronskian $W$ of any fundamental pair of solutions,
Abel's formula gives
\[
 W=\mathrm{const}\cdot z^{-c}(1-z)^{c-a-b-1}.
\]
For rational parameters, $W\in K$. For $j=0,1$, let $\gamma_j$ be the
loop based at $z_*$ that runs along $(0,1)$ to a small circle about $j$,
goes once counterclockwise around it, and returns along the same path. Let
$\gamma_\infty=(\gamma_0\gamma_1)^{-1}$, a positive loop around
infinity in $\pi_1(\mathbb P^1\setminus\{0,1,\infty\},z_*)$.
When comparing marked representations, we keep $0,1,\infty$ fixed.

\subsection{Monodromy and Galois groups}

For a reducible Gauss equation, a monodromy-invariant line is spanned
by an algebraic solution of the form \cite[\S2, p.~112]{Vidunas2007}
\begin{equation}\label{eq:u-form}
 u(z)=z^r(1-z)^s\Pi(z),\quad
 r\in\{0,1-c\},\quad s\in\{0,c-a-b\},\quad \Pi\in\mathbb C[z].
\end{equation}
Here $r$ and $s$ are the leading exponents of $u$ at zero and one,
respectively. Dividing by $z^r(1-z)^s$ cancels the scalar monodromy of
$u$, so the quotient $\Pi$ is single-valued. By the definition of $r$
and $s$, it extends holomorphically to both points with $\Pi(0)\Pi(1)\ne0$.
It has no other finite poles and has moderate growth at infinity, so
$\Pi$ is a polynomial. Its degree belongs to
$\{-a-r-s,-b-r-s\}\cap\mathbb Z_{\ge0}$.

\begin{lemma}\label{lem:gauss-groups}
The Galois group over $K$ of a Gauss equation with rational parameters
is isomorphic to one of $1$, $\mathbb G_a$, $\mathrm{SL}_2$.
If the monodromy is irreducible and infinite, this group is
$\mathrm{SL}_2$.
\end{lemma}

\begin{proof}
Let $\Gamma$ be the monodromy group, let $G$ be its Zariski closure,
and put $G_0=G^\circ$. By Schlesinger's theorem
\cite[Theorem~5.8]{PutSinger2003}, the Galois group over $K$ is $G_0$.
The eigenvalues of the local monodromy matrices are roots of unity,
so $\det\Gamma$ is finite and $G_0\subset\mathrm{SL}_2$.
If $\Gamma$ is finite, then $G_0=1$.

If $\Gamma$ is reducible, choose a basis in which it is upper triangular.
Its diagonal image is finite, since it is generated by the diagonal
parts of two local monodromy matrices, and these diagonal parts have
finite order. Thus $G_0$ is contained in a one-dimensional unipotent
group and is either $1$ or $\mathbb G_a$.

Suppose that $\Gamma$ is irreducible and infinite. Then $G_0\ne1$.
If $G_0\ne\mathrm{SL}_2$, the classification of connected subgroups
of $\mathrm{SL}_2$ \cite[Theorem~4.29]{PutSinger2003} shows that
$G_0$ is conjugate to a torus, a unipotent group, or a Borel subgroup.
In the last two cases the unique invariant line of $G_0$ would be
preserved by $G$, which normalizes $G_0$. This contradicts irreducibility.
Hence $G_0$ is a torus and $\Gamma$ permutes its two eigenlines.
The number of local monodromy matrices exchanging the lines is even,
since $\gamma_0\gamma_1\gamma_\infty=1$, and is positive by irreducibility.
Exactly two matrices therefore exchange the lines. Their projective images are involutions
whose product has finite order, since the third local monodromy matrix
is diagonal and its eigenvalues are roots of unity. The projective
image of $\Gamma$ is therefore finite. The kernel of the projection
consists of scalars and is also finite, since $\det\Gamma$ is finite.
This contradiction proves that $G_0=\mathrm{SL}_2$.
\end{proof}

The Gauss equation with rational parameters is also globally nilpotent
\cite[pp.~381--383]{Messing1972}. The proof of
Lemma~\ref{lem:gauss-groups} is independent of this fact. Pullback
under a finite algebraic cover preserves the identity component of
the Zariski closure of the monodromy group. Corollary~\ref{cor:pullback}
therefore follows from Lemma~\ref{lem:gauss-groups},
Proposition~\ref{prop:blocks}, and Corollary~\ref{cor:finite-span}.

\begin{lemma}\label{lem:projective-descent}
Let $L\subset K$ be a finite extension of $\mathbb C(z)$. Consider two
regular singular systems of rank two over $L$, each with group
$\mathrm{SL}_2$ over $K$. If the systems are isomorphic over $K$, their
projective monodromy representations are conjugate on the open subset
of the curve with function field $L$ where both systems are nonsingular.
\end{lemma}
\begin{proof}
The gauge transformation is defined on a finite cover of the curve.
Removing the branch points and the poles of the gauge transformation
and its inverse, we find that, after conjugation, the projective
representations $\rho_1,\rho_2$ agree on a subgroup of finite index.
Removing additional points induces a surjection on fundamental groups
and preserves the monodromy images. On passing to a normal subgroup
of finite index, we obtain a common image that is Zariski dense in
$\mathrm{PGL}_2$ by Schlesinger's theorem. For any $\gamma$, the
element $\rho_2(\gamma)^{-1}\rho_1(\gamma)$ centralizes this image
and hence is the identity.
\end{proof}

\subsection{Standard germs with a common denominator}\label{sec:fixed}

We compute the invariants in \eqref{eq:rank-formula} for the
family $\mathscr F_N^0$ with the choice of germs made in the
introduction.

Put $L_N=\mathbb C(z)(z^{1/N},(1-z)^{1/N})$ and let $\mu_N$ denote
the group of $N$th roots of unity. The Galois group of $L_N/\mathbb C(z)$
is $\mu_N^2$, which multiplies $z^{1/N}$ and $(1-z)^{1/N}$ independently
by $N$th roots of unity.

\Needspace{10\baselineskip}
\subsubsection{The reducible part}

\begin{proposition}\label{red:main}
The $K$-subalgebra of $\mathscr A_N^0$ generated by the standard
germs of reducible Gauss equations is
\begin{equation}\label{red:ring}
 K[J,\ I_{ij}\ (1\le i<N,\ 0\le j<N)].
\end{equation}
The classes of the derivatives of these primitives form a basis of
the additive part in $K/\partial K$, so $r_{\rm a}=d_N$. Every
standard germ of a reducible equation has the form $\alpha_0+\alpha_1\Phi$,
where $\alpha_0,\alpha_1\in L_N$ and
$\Phi\in\{0,J,I_{ij}:1\le i<N,\ 0\le j<N\}$.
\end{proposition}

\begin{proof}
Let $f=F(a,b;c;z)$, and let $u$ be the solution in~\eqref{eq:u-form}.
If $f/u$ is constant, then $f\in L_N$. Otherwise put $I=f/u$ and
$W=uf'-u'f$. Then $I'=W/u^2$.

The function $I$ has affine monodromy. For the chosen loops
$\gamma_0,\gamma_1$, set $\zeta=e^{2\pi\mathrm{i}/N}$ and write
\[
 I^{\gamma_0}=\zeta^iI,\qquad I^{\gamma_1}=\zeta^jI+\beta,
 \quad 0\le i,j<N,\quad \beta\in\mathbb C.
\]
The multipliers are ratios of the diagonal characters of monodromy
evaluated on the corresponding loops. Since $f$ is single-valued at zero,
the translation term for $\gamma_0$ vanishes.

For $i\ne0$, the integral $I_{ij}$ has the same multipliers. Its
translation term is zero for $\gamma_0$ and equals $b_{ij}$ for $\gamma_1$, where
\[
 b_{ij}=\begin{cases}
 (1-\zeta^j)\mathrm B(i/N,j/N),&j>0,\\
 -2\pi\mathrm{i},&j=0.
 \end{cases}
\]
Here $\mathrm B$ is Euler's beta function, and
$b_{ij}\ne0$. For $j>0$ the formula follows from the expansion
$I_{ij}=\mathrm B(i/N,j/N)+(1-z)^{j/N}\phi(z)$, where $\phi$ is
holomorphic at one. For $j=0$ it follows from the logarithmic term
$-\log(1-z)$. Put
\[
 \Phi_{ij}=
 \begin{cases}
 I_{ij}/b_{ij},&i\ne0,\\
 (1-\zeta^j)^{-1},&i=0,\ j\ne0,\\
 -J/(2\pi\mathrm i),&i=j=0.
 \end{cases}
\]
Under $\gamma_0$ and $\gamma_1$, $\Phi_{ij}$ transforms with the same
multipliers as $I$ and with translation terms zero and one, respectively.
Thus $I-\beta\Phi_{ij}$ transforms by a character of $\mu_N^2$ and is
single-valued on the cover with function field $L_N$. Regular singularity
gives a meromorphic extension to the compact curve, so
$I-\beta\Phi_{ij}\in L_N$. Since $u\in L_N$, this gives the required
affine expressions.
The reverse inclusion follows from the formulas \cite[(8.17.7)]{NIST}
\[
 I_{ij}=\frac Ni z^{i/N}F(i/N,1-j/N;1+i/N;z),\qquad
 J=zF(1,1;2;z).
\]
For $j=0$ the first formula follows by continuation in the second
parameter of the incomplete beta function. The defining integral
still converges for $0<z<1$.

The commutator of the two loops acts on $I_{ij}$ by the nonzero
translation $(\zeta^i-1)b_{ij}$, up to the choice of composition
order. Thus $I_{ij}\notin K$, and the same holds for $J$.
The group $\mu_N^2$ acts on $L_N/\partial L_N$. The nonzero classes $[I_{ij}']$ and $[J']$ lie
in isotypic components corresponding to the distinct characters
$(\zeta_0,\zeta_1)\mapsto\zeta_0^i\zeta_1^j$ and $1$.
They are therefore linearly independent over $\mathbb C$.
By the trace argument following Lemma~\ref{lem:primitives}, the map
$L_N/\partial L_N\to K/\partial K$ is injective, so these classes remain
independent in $K/\partial K$. The result follows from
Lemma~\ref{lem:primitives}.
\end{proof}
\subsubsection{Irreducible classes}

Let $A,B,C\in\mathbb Z/N\mathbb Z$ be the residues of $Na,Nb,Nc$, respectively. By the criterion \eqref{eq:reducibility},
the triples corresponding to irreducible equations form the set
\[
 \Omega_N=\{(A,B,C)\in(\mathbb Z/N\mathbb Z)^3:
 A,B,C-A,C-B\ne0\}.
\]
The commuting involutions
\begin{equation}\label{ir:stu}
 \begin{split}
 \sigma(A,B,C)&=(B,A,C),\\
 \tau(A,B,C)&=(A-C,B-C,-C),\\
 \upsilon(A,B,C)&=(C-A,C-B,C)
 \end{split}
\end{equation}
act on this set. They define an action of $(\mathbb Z/2\mathbb Z)^3$,
which need not be faithful for small $N$.

\begin{lemma}\label{ir:projective-classes}
The marked projective monodromy representations of two irreducible Gauss equations
with parameters in $N^{-1}\mathbb Z$ are conjugate if and only if their residue triples
lie in the same orbit under \eqref{ir:stu}. For orbits with infinite monodromy,
this is equivalent to the corresponding modules being isomorphic over~$K$.
\end{lemma}

\begin{proof}
By Levelt's theorem \cite[Proposition~3.2 and Theorem~3.5]{BH1989},
irreducible hypergeometric monodromy is determined up to conjugacy by the spectra
at $0$ and $\infty$. For parameters $(a,b;c,1)$, the hypothesis of the theorem
is that all the numbers in \eqref{eq:reducibility} are nonintegral.
Repeated eigenvalues within either spectrum are allowed.
Writing $\xi_a=e^{2\pi\mathrm{i}a}$, $\xi_b=e^{2\pi\mathrm{i}b}$, and
$\xi_c=e^{2\pi\mathrm{i}c}$, we obtain the local spectra
$\{1,\xi_c^{-1}\}$, $\{1,\xi_c/(\xi_a\xi_b)\}$, and $\{\xi_a,\xi_b\}$
at $0,1,\infty$, respectively. Projectively conjugate representations differ,
up to conjugacy, by a scalar character $\chi$ satisfying
\[
 \chi(\gamma_0)\in\{1,\xi_c\},\qquad
 \chi(\gamma_1)\in\{1,\xi_a\xi_b/\xi_c\}.
\]
Let $(a',b',c')$ be the parameters of the second equation.
Since $\chi(\gamma_\infty)=(\chi(\gamma_0)\chi(\gamma_1))^{-1}$,
the possibilities, up to interchange of the upper parameters and integral shifts, are
\[
\begin{array}{ccl}
\chi(\gamma_0)&\chi(\gamma_1)&(a',b',c')\\
1&1&(a,b,c)\\
\xi_c&1&(a-c,b-c,-c)\\
1&\xi_a\xi_b/\xi_c&(c-a,c-b,c)\\
\xi_c&\xi_a\xi_b/\xi_c&(-a,-b,-c).
\end{array}
\]
Together with interchange of the upper parameters, these give the orbit
under~\eqref{ir:stu}.

Conversely, $\sigma$ preserves the equation, and the substitutions $y=z^{1-c}v$
and $y=(1-z)^{c-a-b}v$ induce $\tau$ and $\upsilon$, respectively.
Integral parameter shifts are induced by contiguity operators
\cite[Proposition~2.5 and Corollary~2.6]{BH1989}, which are invertible since
$a,b,c-a,c-b\notin\mathbb Z$. Modulo the Gauss equation, each such operator
reduces to one of order at most one. The contiguity operators have rational
coefficients, and the power factors have scalar monodromy. These transformations
therefore preserve the projective representation, including when the monodromy
is finite, and induce isomorphisms of modules over $L_N$. For infinite
monodromy, Lemma~\ref{lem:projective-descent} shows that isomorphism of the
modules over $K$ implies conjugacy of their marked projective monodromy
representations.
\end{proof}

The algebra of standard germs of an orbit will mean the $K$-algebra
generated by all functions in $\mathscr F_N^0$ whose residue triples belong
to the orbit. This includes all admissible integral parameter shifts.

\begin{lemma}\label{ir:one-orbit-generators}
Let $\mathcal O\subset\Omega_N$ be an orbit with infinite monodromy.
If $C=0$, choose a representative $(a,b;1)$ and put $f=F(a,b;1;z)$.
Every standard germ of this orbit then belongs to $L_Nf+L_Nf'$,
and the $L_N$-algebra generated by these germs is $L_N[f,f']$.

If $C\ne0$, choose a representative $(a,b;c)$ with $0<c<1$ and define
$f,g$ by~\eqref{ir:fg} for these parameters.
For $x=(Na,Nb,Nc)\pmod N$, the sets
$\mathcal O_f=\langle \sigma,\upsilon\rangle x$ and
$\mathcal O_g=\tau\mathcal O_f$ are disjoint and have union $\mathcal O$.
A standard germ with residue triple $x'$ belongs to
\[
 \begin{cases}
 L_Nf+L_Nf',&x'\in\mathcal O_f,\\
 L_Ng+L_Ng',&x'\in\mathcal O_g.
 \end{cases}
\]
The $L_N$-algebra generated by the standard germs of the orbit is
$L_N[f,g,f',g']$, and the Wronskian is given by~\eqref{ir:wronskian}.
\end{lemma}

\begin{proof}
The contiguity operators give gauge transformations over $\mathbb C(z)$,
whereas $\tau,\upsilon$ introduce powers of $z$ and $1-z$ whose exponents
have denominators dividing $N$. All coefficients therefore belong to $L_N$.
The gauge transformations induced by $\sigma,\upsilon$ and integral shifts
are single-valued in a punctured neighborhood of zero and intertwine the
local monodromies. When $C\ne0$, the standard germ spans the eigenspace
of the local monodromy at zero for the eigenvalue $1$. Applying this first to $f$ and then to
$z^{c-1}g=F(a-c+1,b-c+1;2-c;z)$ gives the asserted inclusions for
$\mathcal O_f$ and $\mathcal O_g$. The group over $K$ is $\mathrm{SL}_2$
by Lemma~\ref{lem:gauss-groups}, so the entries $f,g,f',g'$ of the
fundamental matrix are linearly independent over $K$ by
Proposition~\ref{prop:blocks}. The two spaces therefore intersect trivially.
Since every standard germ is nonzero, the suborbits are disjoint.
Their union is $\mathcal O$ because the involutions commute.

When $C=0$, the involution $\tau$ fixes the residues and the local monodromy at
zero is unipotent. If it were trivial, the local monodromies at one and infinity
would be mutually inverse, contrary to irreducibility. The standard germ therefore
spans the unique invariant line at zero, and the above gauge transformations
carry this line to the corresponding line of the transformed equation.
This proves the inclusion in $L_Nf+L_Nf'$.
The reverse inclusions of algebras follow from~\eqref{ir:fg} and the derivative
formula~\eqref{eq:derivative}. Abel's formula and the leading terms at zero
give~\eqref{ir:wronskian}.
\end{proof}

Without the assumption of infinite monodromy, the suborbits can intersect,
but only in the finite dihedral case. Indeed, for $C\ne0$ an intersection
forces $C=N/2$. The equality $\tau x=x$ is impossible, and
$\tau x=\upsilon x$ gives $2A=0$, contrary to $A\notin\{0,C\}$.
The remaining possibilities, $\tau x=\sigma x$ and $\tau x=\sigma\upsilon x$,
give $A-B=C$ and $A+B=0$, respectively. In either case two exponent
differences are half-integers. The remaining difference is $c-a-b$ in the
first case and $b-a$ in the second. It is congruent to $-2A/N$ modulo
$\mathbb Z$ and is nonintegral because $A\notin\{0,N/2\}$.
Two of the local projective monodromies are involutions and their product
has finite order, so the group is finite dihedral. For example,
$\tau x=\sigma x$ when $N=4$ and $x=(1,3,2)$.

By Proposition~\ref{prop:blocks}, the elements of each chosen pair or
quadruple are linearly independent modulo $K$. Thus the rank in
Proposition~\ref{prop:blocks} is $r_\lambda=2$ if $C=0$ and $r_\lambda=4$
if $C\ne0$. Orbits with finite monodromy contribute only elements of $K$.
Together with Proposition~\ref{red:main}, this proves that
$K+\operatorname{span}_K\mathscr F_N^0$ is finite-dimensional.
To apply Proposition~\ref{prop:blocks} and Corollary~\ref{cor:finite-span},
it remains to count the classes.

\begin{lemma}\label{lem:branch-ranks}
After adjoining all analytic continuations of the standard germs,
the additive rank is still $d_N$, and the rank $r_\lambda$ of each
irreducible class with infinite monodromy is four.
\end{lemma}

\begin{proof}
Continuation along a closed path $\gamma$ gives
\[
 I_{ij}^{\gamma}=\chi_{ij}(\gamma)I_{ij}+c_{ij,\gamma},
 \qquad J^\gamma=J+d_\gamma,
 \quad \chi_{ij}(\gamma)\in\mu_N,\quad c_{ij,\gamma},d_\gamma\in\mathbb C.
\]
Thus the continuations of the reducible generators belong to
$K+KJ+\sum_{i,j}KI_{ij}$, with the index ranges in \eqref{red:ring}.

When the monodromy is irreducible, the orbit of any nonzero solution spans
the entire two-dimensional solution space. Thus the continuations give two
independent solutions for each class. Their derivatives also belong to the
$K$-linear span of the family, since \eqref{eq:derivative} is preserved by
continuation. The chosen coordinates therefore have rank four.
\end{proof}

\subsection{Counting the classes of equations}\label{sec:counting}

The subsets of $\Omega_N$ defined by $C=0$ and $C\ne0$ are invariant
under~\eqref{ir:stu}. In Burnside's formula we use the group
$(\mathbb Z/2\mathbb Z)^3$ whether or not its action is faithful.

\begin{proposition}\label{prop:burnside}
The number of orbits in $\Omega_N$ with $C=0$ is $r_0(N)$
of \eqref{eq:d-r-zero}. The number with $C\ne0$ is
$\mathfrak B(N)$ of \eqref{eq:burnside-number}.
\end{proposition}

\begin{proof}
First take the orbits of $\sigma$, that is, unordered pairs with repetition,
and apply Burnside's lemma to the remaining action. If an involution of
a set of $n$ elements has $h$ fixed points, it fixes
\[
 \frac{h(h+1)}2+\frac{n-h}2=\frac{n+h^2}2
\]
unordered pairs. For $C=0$, the remaining involution changes both signs.
Negation on the $n=N-1$ nonzero elements has $h=\mathbf1_{2\mid N}$ fixed
points. Thus the number of orbits is
$\bigl(n(n+1)+n+h^2\bigr)/4=\lfloor N^2/4\rfloor$.

Suppose $C\ne0$, $N\ge2$, and put $n=N-2$. The four transformations
$1,\upsilon,\tau,\tau\upsilon$ act on the unordered pairs, together with
their label $C$. The identity fixes $(N-1)n(n+1)/2$ elements.
The number fixed by $\upsilon$ is $\tfrac12\sum_{C\ne0}(n+h_C^2)$, where
$h_C$ counts the solutions of $2A=C$ modulo $N$. For odd $N$, each $h_C=1$.
For even $N$, we have $h_C=2$ for the $N/2-1$ nonzero even residues $C$
and $h_C=0$ for the others. Fixed points of $\tau$ and $\tau\upsilon$
can occur only for $C=-C\ne0$, that is, for $C=N/2$ with $N$ even.
The involutions $A\mapsto A-C$ and $A\mapsto-A$ on the $n$ admissible
elements then have no fixed points, so each fixes $n/2$ unordered pairs.
Averaging over the four transformations gives \eqref{eq:burnside-number}.
For $N=1$, the subset with $C\ne0$ is empty and the formula still holds.
\end{proof}

\subsection{Finite projective classes}
\label{sec:finite-count}

We compute the number $s(N)$ of finite irreducible classes, keeping the
points $0,1,\infty$ marked.

Write the local exponent differences as
\begin{equation}\label{eq:finite-exponents}
 (\theta_0,\theta_1,\theta_\infty)
   =(1-c,\ c-a-b,\ b-a).
\end{equation}
The inverse transformation is
\begin{equation}\label{eq:finite-parameters}
 c=1-\theta_0,\qquad
 a=\frac{1-\theta_0-\theta_1-\theta_\infty}{2},\qquad
 b=\frac{1-\theta_0-\theta_1+\theta_\infty}{2}.
\end{equation}
By the proof of Lemma~\ref{lem:gauss-groups}, the projective monodromy is finite
if and only if the linear monodromy is finite. In the finite irreducible
case, all $\theta_i$ are nonintegral. Indeed, a local monodromy matrix of finite
order with repeated eigenvalues is scalar. If one of the three local matrices
is scalar, the other two are inverses up to a scalar and the representation
is reducible.

\begin{externaltheorem}[Schwarz's classification]
Suppose that the parameters of the hypergeometric equation are rational and its
monodromy is irreducible. The projective monodromy is finite if and only if
permutations of the exponent differences, changes of sign, and integral shifts
with even sum take the triple \eqref{eq:finite-exponents} to either
\[
 (1/2,1/2,\vartheta),\qquad \vartheta\in\mathbb Q,\quad 0<\vartheta\le1/2,
\]
or one of the fourteen triples in Table~\ref{tab:finite-schwarz}.
In the first case the projective group is dihedral. The projective groups in
the exceptional cases are given in the table.
\end{externaltheorem}

For this form of Schwarz's list, see
\cite[p.~250 and Appendix~A.6, p.~278]{Vidunas2013}. For the dihedral series,
see also \cite[\S2.2, p.~144]{Vidunas2011}.
The algebraic solutions in the reducible case were accounted for in
Section~\ref{sec:fixed}.

By Lemma~\ref{ir:projective-classes}, the exponent differences determine
the marked projective class up to the transformations
\begin{equation}\label{eq:finite-equivalence}
 \theta'_i=\varepsilon_i\theta_i+n_i\quad(i=0,1,\infty),\qquad
 \varepsilon_i\in\{1,-1\},\quad n_i\in\mathbb Z,\quad
 \sum_i n_i\in2\mathbb Z.
\end{equation}
Indeed, $\sigma$ changes the sign of $\theta_\infty$, and $\upsilon$ changes
the signs of $\theta_1,\theta_\infty$. The transformation $\tau$, represented
by $(a-c+1,b-c+1,2-c)$, changes the sign of $\theta_0$. These transformations
generate all independent changes of sign. By \eqref{eq:finite-parameters},
integral shifts of $a,b,c$ correspond precisely to integral shifts of the
differences with even sum. The marked points are kept fixed
in \eqref{eq:finite-equivalence}.

\begin{lemma}\label{lem:finite-denominator}
Let $\theta=(\theta_0,\theta_1,\theta_\infty)\in\mathbb Q^3$. Let $m$ be
the least positive integer for which $m\theta\in\mathbb Z^3$, and put
$\eta=m(1-\theta_0-\theta_1-\theta_\infty)$.
The least common denominator of the parameters among representatives of the
class of $\theta$ under \eqref{eq:finite-equivalence} is
\begin{equation}\label{eq:finite-minimal-denominator}
 \mathfrak d(\theta)=
 \begin{cases}
 m,&\eta\equiv0\pmod2,\\
 2m,&\eta\equiv1\pmod2.
 \end{cases}
\end{equation}
More precisely, the class has a representative with
$a,b,c\in N^{-1}\mathbb Z$ if and only if $\mathfrak d(\theta)\mid N$.
The integer $\mathfrak d(\theta)$ is invariant under
\eqref{eq:finite-equivalence} and under permutation of the coordinates.
\end{lemma}

\begin{proof}
By \eqref{eq:finite-exponents}, the condition $m\mid N$ is necessary.
Under this condition, \eqref{eq:finite-parameters} imposes just one further
requirement,
\[
 N(1-\theta_0-\theta_1-\theta_\infty)\in2\mathbb Z.
\]
Writing $N=km$, we obtain $k\eta\in2\mathbb Z$, which gives
\eqref{eq:finite-minimal-denominator}. Changing the sign of $\theta_i$
adds $2N\theta_i$ to the integer in the display. Shifts with even sum
change it by an even multiple of $N$, and permutations preserve the sum.
Thus no other representative has a smaller denominator.
\end{proof}

\subsubsection{Dihedral classes}

By Schwarz's classification, up to \eqref{eq:finite-equivalence} and
permutation of the coordinates, a dihedral class has the form
\begin{equation}\label{eq:finite-dihedral-normal}
 \left(\frac12,\frac12,\vartheta\right),\qquad
 \vartheta\in\mathbb Q,\quad 0<\vartheta\le\frac12.
\end{equation}
By Lemma~\ref{lem:finite-denominator}, the class with exponent differences
\eqref{eq:finite-dihedral-normal} has a representative with parameters
$a,b,c\in N^{-1}\mathbb Z$ if and only if
\[
 2\mid N,\qquad N\vartheta\in2\mathbb Z.
\]
Hence
\[
 \vartheta=\frac{2j}{N},\qquad
 1\le j\le\left\lfloor\frac N4\right\rfloor.
\]
Distinct values of $\vartheta$ in this range are inequivalent
under \eqref{eq:finite-equivalence}. If $\vartheta\ne\frac12$, the three
possible positions of $\vartheta$ give three distinct marked classes.
If $\vartheta=\frac12$, the three positions give the same class, and this
value occurs precisely when $4\mid N$. Thus the dihedral contribution is
\begin{equation}\label{eq:finite-dihedral-count}
 s_{\mathrm{dih}}(N)=
 3\left\lfloor\frac N4\right\rfloor\mathbf1_{2\mid N}
 -2\mathbf1_{4\mid N}.
\end{equation}
A finite cyclic projective group gives a reducible representation and
contributes no classes to this count.

\subsubsection{The fourteen exceptional types}

Table~\ref{tab:finite-schwarz} lists the exceptional types from
\cite[p.~250]{Vidunas2013}. The numbers $m,\eta,\mathfrak d$ are defined in
Lemma~\ref{lem:finite-denominator}, and $w$ is the number of marked classes
obtained by permuting the exponent differences in a row.

\begin{table}[htbp]
\centering
\small
\renewcommand{\arraystretch}{1.25}
\begin{tabular}{cclrrrr}
\hline
No.&Group&$(\theta_0,\theta_1,\theta_\infty)$&$m$&$\eta$&$\mathfrak d$&$w$\\
\hline
1 &$A_4$&$(1/2,1/3,1/3)$&6&$-1$&12&3\\
2 &$A_4$&$(1/3,1/3,2/3)$&3&$-1$&6&1\\
3 &$S_4$&$(1/2,1/3,1/4)$&12&$-1$&24&6\\
4 &$S_4$&$(2/3,1/4,1/4)$&12&$-2$&12&3\\
5 &$A_5$&$(1/2,1/3,1/5)$&30&$-1$&60&6\\
6 &$A_5$&$(1/2,1/3,2/5)$&30&$-7$&60&6\\
7 &$A_5$&$(1/2,1/5,2/5)$&10&$-1$&20&6\\
8 &$A_5$&$(1/3,1/3,2/5)$&15&$-1$&30&3\\
9 &$A_5$&$(1/3,2/3,1/5)$&15&$-3$&30&3\\
10&$A_5$&$(2/3,1/5,1/5)$&15&$-1$&30&3\\
11&$A_5$&$(1/3,2/5,3/5)$&15&$-5$&30&3\\
12&$A_5$&$(1/3,1/5,3/5)$&15&$-2$&15&6\\
13&$A_5$&$(1/5,1/5,4/5)$&5&$-1$&10&1\\
14&$A_5$&$(2/5,2/5,2/5)$&5&$-1$&10&1\\
\hline
\end{tabular}
\par\vspace{5pt}
\caption{Least common denominators of the parameters and numbers of marked
projective classes for the exceptional finite types.}
\label{tab:finite-schwarz}
\end{table}

Put $\delta(t)=\min_{k\in\mathbb Z}|t-k|$. By \eqref{eq:finite-equivalence},
permutations of a given row with distinct ordered triples of $\delta$-values
give distinct marked classes. Conversely, suppose the ordered triples agree.
For each $0<u<1/2$, the number of positions in which $u$ is replaced by
$1-u$ equals the number in which $1-u$ is replaced by $u$, since permutation
preserves both multiplicities. Thus an even number of positions change.
In each changed position, reverse the sign and add~$1$. Leave the remaining
coordinates, including any equal to $1/2$, unchanged. The shifts have even
sum, so the two permutations are equivalent by~\eqref{eq:finite-equivalence}.
It follows that $w=3!/\prod_v\nu_v!$, where
$\nu_v=\#\{i\in\{0,1,\infty\}:\delta(\theta_i)=v\}$ and the product is
over the distinct values $\delta(\theta_i)$. For instance, in row~9,
interchanging $1/3$ and $2/3$ amounts to changing the signs of the first
two coordinates and shifting by $(1,1,0)$, since
\[
 (2/3,1/3,1/5)=(-1/3,-2/3,1/5)+(1,1,0).
\]
Thus the position of $1/5$ determines the class and $w=3$.
The fourteen rows have pairwise distinct multisets of $\delta$-values, and
none has two entries equal to $1/2$. Hence distinct rows give disjoint
sets of classes, all disjoint from the dihedral series.

\begin{proposition}\label{prop:finite-count}
The number of irreducible marked projective classes with finite monodromy
having a representative with parameters in $N^{-1}\mathbb Z$ equals
$s(N)$ in \eqref{eq:finite-correction}.
\end{proposition}

\begin{proof}
The dihedral contribution is given by \eqref{eq:finite-dihedral-count}.
By Lemma~\ref{lem:finite-denominator}, an exceptional row with least
denominator $\mathfrak d$ contributes all its $w$ classes precisely when
$\mathfrak d\mid N$. Grouping the rows by $\mathfrak d$ gives
\[
\begin{array}{c|rrrrrrrr}
\mathfrak d&6&10&12&15&20&24&30&60\\\hline
\sum w&1&2&6&6&6&6&12&12.
\end{array}
\]
The classes are pairwise distinct and exhaust the finite irreducible cases
by Schwarz's classification.
\end{proof}

Since $\theta_0\notin\mathbb Z$ in the finite irreducible case, all $s(N)$
classes are represented by orbits with $C\ne0$.

The formulas for $r_0(N)$, $\mathfrak B(N)$, and $s(N)$ were also checked by
exact enumeration of the orbits in $\Omega_N$ for $1\le N\le90$.
For this check we used the interlacing criterion
\cite[Theorem~4.8]{BH1989}, which is independent of Schwarz's list. When
$C\ne0$, the monodromy is finite if and only if
\[
 \min(\{kA/N\},\{kB/N\})<\{kC/N\}<\max(\{kA/N\},\{kB/N\})
\]
for every integer $k$ coprime to $N$. Here $\{x\}=x-\lfloor x\rfloor$, and
$A,B,C$ are any integer representatives of the residue classes. Comparisons
in integer arithmetic confirmed all three formulas. The proofs above are
independent of the enumeration. The source code \texttt{check\_counts.cpp}
and the table \texttt{counts.tsv} accompany this paper as ancillary files.

\subsection{Proof of the main theorem}

Table~\ref{tab:block-ranks} gives the invariants in
Proposition~\ref{prop:blocks}. The second column gives the number of marked
projective classes. The last two give their contributions to
$t=\dim_K((K+\operatorname{span}_K\mathscr F)/K)$ for the standard germs
and for all branches, respectively.

\begin{table}[htbp]
\centering
\small
\renewcommand{\arraystretch}{1.3}
\begin{tabular}{lccc}
\hline
Part of the family & Number of classes & Standard germs & All branches\\
\hline
Reducible & --- & $d_N$ & $d_N$\\
Irreducible, $C=0$ & $r_0(N)$ & $2r_0(N)$ & $4r_0(N)$\\
\shortstack[l]{Irreducible, $C\ne0$,\\infinite monodromy} & $r_1(N)$ & $4r_1(N)$ & $4r_1(N)$\\
\shortstack[l]{Irreducible,\\finite monodromy} & $s(N)$ & $0$ & $0$\\
\hline
\end{tabular}
\par\smallskip
\caption{Contributions of the parts of the Gauss family.}
\label{tab:block-ranks}
\end{table}

\begin{proof}[Proof of Theorem~\ref{thm:structure}]
Lemma~\ref{lem:gauss-groups} gives the Galois groups. By
Lemma~\ref{ir:projective-classes}, the sets $\Lambda_0,\Lambda_1$ correspond
to the orbits with infinite monodromy for $C=0$ and $C\ne0$, respectively.
Every irreducible class with $C=0$ has infinite monodromy, since the finite
case requires $1-c\notin\mathbb Z$ (Section~\ref{sec:finite-count}).
Proposition~\ref{red:main} gives $r_{\rm a}=d_N$.
Propositions~\ref{prop:burnside} and~\ref{prop:finite-count} give the counts
$r_0(N)$ and $r_1(N)=\mathfrak B(N)-s(N)$.
Lemma~\ref{ir:one-orbit-generators} gives ranks two and four for the
respective classes with infinite monodromy. Proposition~\ref{prop:blocks}
and Corollary~\ref{cor:finite-span}, together with~\eqref{eq:rank-formula},
give
\[
 t=d_N+2r_0(N)+4r_1(N),\qquad q=r_1(N),
\]
which yields \eqref{eq:main-presentation}, \eqref{eq:dimension}, and pure
transcendence of the field of fractions. For all analytic continuations,
Lemma~\ref{lem:branch-ranks} gives $t=d_N+4(r_0(N)+r_1(N))$ and
$q=r_0(N)+r_1(N)$. The same argument gives \eqref{eq:continuation-dimension}.

For the coordinate presentation, take the representatives chosen in the
introduction and put $X_{\lambda,0}=f_\lambda$, $X_{\lambda,1}=f'_\lambda$
for $\lambda\in\Lambda_0$, and
\[
 Z_\kappa=\begin{pmatrix}
 f_\kappa&g_\kappa\\
 f'_\kappa/W_\kappa&g'_\kappa/W_\kappa
 \end{pmatrix},
\]
where $W_\kappa=f_\kappa g'_\kappa-f'_\kappa g_\kappa$ is given
in \eqref{ir:wronskian}. List the primitives in \eqref{red:ring} in any
fixed order as $T_1,\ldots,T_{d_N}$. Use the same symbols for the
corresponding indeterminates, including the entries of $Z_\kappa$.
The isomorphism below sends each indeterminate on the right to the function
with the same name on the left. With $1\le j\le d_N$, $\lambda\in\Lambda_0$,
and $\kappa\in\Lambda_1$, we have
\begin{equation}\label{eq:wolfart-coordinate-ring}
 \mathscr A_N^0\simeq
 \frac{K[T_j,X_{\lambda,0},X_{\lambda,1},(Z_\kappa)_\kappa]}
 {(\det Z_\kappa-1:\kappa\in\Lambda_1)}.
\end{equation}
Fix $\kappa\in\Lambda_1$, write $(a,b;c)=(a_\kappa,b_\kappa;c_\kappa)$,
and use the notation of part~\textup{(iii)} for the four original germs.
Substituting $f_\kappa=F$, $g_\kappa=z^{1-c}\widehat F$, and
\eqref{eq:derivative} in~\eqref{ir:wronskian}, then multiplying by $z^c$,
gives $Q_\kappa\in I_{\mathscr F_N^0}$. The coefficients $ab/c$ and
$(a-c+1)(b-c+1)/(2-c)$ are nonzero by irreducibility. Thus the change
of coordinates from $F,\widehat F,F_1,\widehat F_1$ to
$f_\kappa,g_\kappa,f'_\kappa,g'_\kappa$ is invertible over $K$, and
$Q_\kappa$ generates the ideal of this block.

All these coordinates are $K$-linear combinations of finitely many standard
germs, and each standard germ is an affine linear expression in the
coordinates. Corollary~\ref{cor:finite-span} therefore gives the ideal in the
variables of the entire original family. It is generated by the affine linear
relations and one quadric for each $\kappa\in\Lambda_1$. No further generators involving more than one block are needed.
\end{proof}

For a proper subfamily of the original functions, a block contributes a
quadric only if the subfamily has rank four in that block. At smaller rank
only linear relations remain within the block.

\begin{proposition}\label{prop:gauss-coefficient-field}
Let $\Lambda_{\rm fin}$ denote the set of irreducible orbits with finite
monodromy. For each $\mu\in\Lambda_{\rm fin}$ choose a representative
$(a_\mu,b_\mu;c_\mu)$ with $0<c_\mu<1$ and define the algebraic functions
$f_\mu,g_\mu$ by~\eqref{ir:fg}. Put
\[
 L_N^{\rm fin}=L_N(f_\mu,g_\mu:\mu\in\Lambda_{\rm fin}).
\]
This is a finite extension of $L_N$.
There is a finite subfamily $\mathscr B\subset\mathscr F_N^0$ such that $1$
and the elements of $\mathscr B$ are linearly independent over $K$, and
every $y\in\mathscr F_N^0\setminus\mathscr B$ has a unique expression
\[
 y=\alpha_{y,0}+\sum_{e\in\mathscr B}\alpha_{y,e}e,\qquad
 \alpha_{y,0},\alpha_{y,e}\in L_N^{\rm fin}.
\]
For germs in the reducible part and in irreducible orbits with infinite
monodromy, the coefficients belong to $L_N$. As in part~\textup{(iii)} of
Theorem~\ref{thm:structure}, $X_y$ denotes the indeterminate corresponding
to the standard germ $y$. The subfamily
$\mathscr B$ can be chosen so that the full ideal is
\begin{equation}\label{eq:gauss-coefficient-ideal}
 I_{\mathscr F_N^0}=
 \Bigl(X_y-\alpha_{y,0}-\sum_{e\in\mathscr B}\alpha_{y,e}X_e:
            y\notin\mathscr B\Bigr)
 +(Q_\kappa:\kappa\in\Lambda_1),
\end{equation}
where $Q_\kappa$ is given by~\eqref{eq:four-gauss}.
The same generators define the ideal over $L_N^{\rm fin}$.
\end{proposition}

\begin{proof}
For the additive part, include in $\mathscr B$ the functions $F(1,1;2;z)$
and $F(i/N,1-j/N;1+i/N;z)$ with indices as in~\eqref{red:ring}. For each
orbit with infinite monodromy and $C=0$, take $F(a,b;1;z)$ and
$F(a+1,b+1;2;z)$. For $C\ne0$, take the four functions
$F,\widehat F,F_1,\widehat F_1$ from part~\textup{(iii)}
of Theorem~\ref{thm:structure}.
The change to the coordinates of~\eqref{eq:wolfart-coordinate-ring} is
invertible over $L_N$. Hence $1$ and the elements of $\mathscr B$ are
linearly independent over $K$, and the ideal of relations among the
elements of $\mathscr B$ is generated by the polynomials $Q_\kappa$.
Proposition~\ref{red:main} and Lemma~\ref{ir:one-orbit-generators} give
affine linear expressions over $L_N$ for the remaining generators in the
reducible part and the orbits with infinite monodromy. For finite
monodromy, the same contiguity relations, Euler's transformation, and the
factor $z^{1-c}$ express the standard germs in terms of the algebraic pairs
$f_\mu,g_\mu$ and their derivatives, all of which belong to the finite
extension $L_N^{\rm fin}$. In this case the affine linear expression
specifies the chosen algebraic branch. Eliminating the indeterminates
indexed by germs outside $\mathscr B$ gives~\eqref{eq:gauss-coefficient-ideal}.
All coefficients belong to $L_N^{\rm fin}$, and the same elimination
works over this field.
\end{proof}

\subsection{Consequences of the formula}
\label{sec:extensions}

It follows directly from \eqref{eq:d-r-zero}--\eqref{eq:dimension} that
\[
 D_N=\begin{cases}
 (3N^3+3N^2+N+1)/8-18\mathbf1_{15\mid N},&N\ \text{odd},\\
 (3N^3+3N^2+10N-16)/8-3s(N),&N\ \text{even}.
 \end{cases}
\]
In particular, $D_p=(3p^3+3p^2+p+1)/8$ for primes $p\ge3$.
Some values are
\[
 \begin{array}{c|rrrrrrrrrrr}
 N&1&2&3&4&5&6&10&12&15&30&60\\\hline
 D_N&1&5&14&30&57&88&399&673&1334&10372&82159.
 \end{array}
\]

The function $\log z$ is transcendental over
$\operatorname{Frac}\mathscr A_N^{\mathrm{an}}$. By
Lemma~\ref{lem:branch-ranks}, the same primitives $I_{ij},J$ as in
Proposition~\ref{red:main} generate the additive part for all continuations.
The class $[1/z]$ does not lie in the span of the classes $[I_{ij}']$, $[J']$.
If it did, the trace argument following Lemma~\ref{lem:primitives} would
give a relation in $L_N/\partial L_N$. Averaging over $\mu_N^2$
annihilates all $[I_{ij}']$ and gives
\[
 \frac{dz}{z}-c\frac{dz}{1-z}=dr,\qquad c\in\mathbb C,\quad r\in\mathbb C(z).
\]
The differential on the left has residue $1$ at zero, whereas an exact
rational differential has zero residues. By Proposition~\ref{prop:blocks},
adjoining $\log z$ increases the additive rank, and hence the transcendence
degree, by one.

For $N=2$, put $F(z)={}_2F_1(1/2,1/2;1;z)$. The algebra of standard
germs $\mathscr A_2^0$ is generated by the five algebraically independent
functions
\[
 F(z),\quad F'(z),\quad \arcsin\sqrt z,\quad
 \operatorname{artanh}\sqrt z,\quad -\log(1-z).
\]
Put $F_1(z)={}_2F_1(3/2,3/2;2;z)$ and $\widetilde F(z)=F(1-z)$, and
take the standard branches on $0<z<1$. The continuation formula
\cite[(15.8.10)]{NIST} gives $F=-\pi^{-1}\widetilde F\log(1-z)+\phi$,
where $\phi$ is holomorphic at $z=1$. Thus a positive circuit about $1$
sends $F$ to $F-2\mathrm i\widetilde F$. Using $F'=F_1/4$ and Abel's
formula, with the leading term as $z\to1$, we obtain Legendre's relation
in the form
\begin{equation}\label{eq:sharp}
 F(z)F_1(1-z)+F_1(z)F(1-z)=\frac4{\pi z(1-z)}.
\end{equation}
The monodromy is irreducible by~\eqref{eq:reducibility} and infinite
because of the logarithmic term. The group over $K$ is therefore
$\mathrm{SL}_2$ by Lemma~\ref{lem:gauss-groups}. Up to nonzero constant
factors, the four functions in~\eqref{eq:sharp} are the entries of a
fundamental matrix. By Proposition~\ref{prop:blocks}, the ideal of relations
among these four functions is generated by~\eqref{eq:sharp}, and any three of
them are algebraically independent. This proves that the degree bound
of two in Theorem~\ref{thm:general} is sharp. For the full algebra
$\mathscr A_2^{\mathrm{an}}$, the three independent primitives adjoined to
this block bring the transcendence degree to $6$. After elimination of the
affine linear relations, the remaining ideal is generated by the single
quadric~\eqref{eq:sharp}.
\section{Global nilpotence and \texorpdfstring{$G$}{G}-operators}\label{sec:arithmetic}

We give arithmetic conditions under which the group hypotheses of
Theorem~\ref{thm:general} hold. A module over
$\overline{\mathbb Q}(\mathcal X)$, where $\mathcal X$ is a smooth
irreducible curve, is called globally nilpotent if both the module and
$\mathcal X$ are defined over a number field and its $p$-curvature is
nilpotent at all but finitely many finite places of good reduction.

Let $M$ be a differential module on a smooth curve over a number field.
Fix a finite place of good reduction with residue characteristic $p$.
For a local vector field $\xi$ on the special fiber at this place, let $\nabla_\xi$
denote covariant differentiation along $\xi$ and let $\xi^{[p]}$ be the
$p$-fold iterate of $\xi$. The $p$-curvature of $M$ is given by
$\psi_{M,p}(\xi)=\nabla_\xi^p-\nabla_{\xi^{[p]}}$.
Global nilpotence is preserved under algebraic pullbacks defined over
$\overline{\mathbb Q}$ and under passage to subquotients, since both
operations are compatible with $p$-curvature. For the determinant
module we have
\[
 \psi_{\det M,p}(\xi)=\operatorname{tr}(\psi_{M,p}(\xi))\,\mathrm{id}_{\det M}.
\]
In particular, if the $p$-curvature of $M$ is nilpotent, that of its
determinant vanishes. In rank one, nilpotent $p$-curvature is
equivalent to vanishing $p$-curvature. We recall the arithmetic results
needed for globally nilpotent modules and $G$-operators.

A power series $f(z)=\sum_{n\ge0}a_nz^n$ with coefficients in a number field is called
a $G$-function if it satisfies a nonzero linear differential equation
over $\overline{\mathbb Q}(z)$ and both the absolute values of all
conjugates of $a_n$ and the least common denominator of
$a_0,\ldots,a_n$ grow at most exponentially in $n$. The differential
order of a nonzero $G$-function is the order of its minimal operator
over $\overline{\mathbb Q}(z)$.

\Needspace{4\baselineskip}
By a $G$-operator we mean an operator over $\overline{\mathbb Q}(z)$
whose companion system $Y'=AY$ satisfies Galochkin's condition
(see \cite[Ch.~VIII]{DGS1994} and \cite[\S2]{FR2022}).
Let $A_0$ be the identity matrix, set $A_{n+1}=A_n'+A_nA$, and let
$\Theta\in\overline{\mathbb Q}[z]\setminus\{0\}$ be a polynomial of
least degree clearing the denominators of $A$. Let $\mathfrak D_\ell\ge1$ be the least integer for which all
coefficients of the polynomial matrices $\mathfrak D_\ell\Theta^nA_n/n!$,
$0\le n\le\ell$, are algebraic integers. Galochkin's condition requires
that $\mathfrak D_\ell$ grow at most exponentially in $\ell$.

\Needspace{13\baselineskip}
\begin{externaltheorem}[Bost {\cite[Theorem~2.9, \S3.4, p.~189]{Bost2001}}]
Let $M$ be a differential module of rank one on a smooth curve over a
number field $k$. Suppose that there is a set $\Sigma$ of rational
primes satisfying
\begin{equation}\label{eq:summable-primes}
 \sum_{p\in\Sigma}\frac{\log p}{p}<\infty
\end{equation}
such that the $p$-curvature of $M$ vanishes at every finite place of
good reduction of $k$ above a prime $p\notin\Sigma$.
Then $M$ becomes trivial over a finite algebraic extension of the
function field.
\end{externaltheorem}

Over a nonempty open subset of the curve, the nonzero vectors in the
line bundle $M$ form a principal $\mathbb G_m$-bundle. Its horizontal
foliation is $p$-closed when the $p$-curvature vanishes, and Bost's
Theorem~2.9 gives a finite \'etale cover trivializing the connection.
In \cite[\S3.4]{Bost2001}, vanishing of the $p$-curvature is required
only at the places of good reduction above primes $p\notin\Sigma$,
where $\Sigma$ satisfies~\eqref{eq:summable-primes}.\footnote{Bost's wording on p.~189 is
\textquotedblleft a set $S$ of rational primes which has
\textquoteleft density zero\textquoteright\ in the sense that
$\sum_{p\in S}\log p/p<\infty$\textquotedblright.}
The primes below places of bad reduction may be added to $\Sigma$.

\begin{proposition}\label{prop:gn-groups}
Let $M$ be a differential module of rank at most two over
$F_0=\overline{\mathbb Q}(\mathcal X)$, where $\mathcal X$ is a smooth
irreducible curve over $\overline{\mathbb Q}$. Suppose that $M$ and
$\mathcal X$ are defined over a number field $k$ and that there is a
set $\Sigma$ of rational primes satisfying~\eqref{eq:summable-primes}
such that the $p$-curvature of $M$ is nilpotent at every finite place
of good reduction of $k$ above a prime $p\notin\Sigma$.
After extension of constants to $\mathbb C$, the identity component
of the differential Galois group of $M$ is isomorphic to one of
$1$, $\mathbb G_a$, $\mathrm{SL}_2$.
In particular, the conclusion holds for every globally nilpotent module
of rank at most two.
\end{proposition}

\begin{proof}
Choose a nonconstant function $\zeta\in F_0$ and use the derivation
$d/d\zeta$. Let $E/F_0$ be a Picard--Vessiot field for $M$ with group
$H$. The field $F_1=E^{H^\circ}$ is finite over $F_0$ and
algebraically closed in $E$. Over $F_1$ the group of the module is
the connected group $G=H^\circ$. The field $F_1$ is the function field
of a smooth curve over $\overline{\mathbb Q}$. This curve, the finite
map to $\mathcal X$, and each submodule considered below are defined
over a finite extension of $k$. After deleting finitely many points
of the curves and excluding finitely many rational primes, all these
data admit models of good reduction. By the functoriality of
$p$-curvature under pullback and passage to submodules
\cite[Proposition~5.7 and Theorem~5.9]{Katz1970}, the arithmetic
hypothesis of the proposition is preserved after adjoining finitely
many primes to $\Sigma$.

The assertion is immediate in rank zero. In rank one, Bost's theorem
shows that the solutions are algebraic over $F_1$ and hence belong
to $F_1$. Thus $G=1$.

Suppose the rank is two, and let $Y$ be a fundamental matrix. At
every place under consideration above $p\notin\Sigma$, the
$p$-curvature of the determinant module vanishes. By Bost's theorem
$\det Y$ is algebraic over $F_1$, so $\det Y\in F_1^\times$ and
$G\subset\mathrm{SL}_2$. If $G\ne\mathrm{SL}_2$, then $G$ is
solvable and hence preserves a line in the solution space by the
Lie--Kolchin theorem \cite[Theorems~4.29 and~A.46]{PutSinger2003}.
Under the Tannakian correspondence \cite[Theorem~2.33]{PutSinger2003},
this line corresponds to a differential submodule $\mathcal N$ of rank
one over $F_1$. Its $p$-curvature is nilpotent, hence zero, at every
place under consideration above $p\notin\Sigma$. By Bost's theorem
the solutions of $\mathcal N$ are algebraic over $F_1$. Since they
lie in $E$, the submodule $\mathcal N$ is trivial over $F_1$.
Thus $G$ fixes a nonzero vector. As $G\subset\mathrm{SL}_2$, it is
conjugate to a subgroup of $\mathbb G_a$. It follows that $G=1$ or
$G\simeq\mathbb G_a$.

Since $F_0/\overline{\mathbb Q}$ is regular, the tensor product
$F_0\otimes_{\overline{\mathbb Q}}\mathbb C$ is a domain. Put
$F_{0,\mathbb C}=\operatorname{Frac}
(F_0\otimes_{\overline{\mathbb Q}}\mathbb C)$.
By \cite[Proposition~2.3]{BHHP2021}, the group over $F_{0,\mathbb C}$
is $H_{\mathbb C}$ and its identity component is
$(H^\circ)_{\mathbb C}$. The three possibilities are therefore
preserved under extension of constants.
\end{proof}

The argument uses only the known rank-one case of the $p$-curvature
conjecture. It requires neither the Grothendieck--Katz conjecture in
rank two nor the Bombieri--Dwork conjecture.

\paragraph{\texorpdfstring{$G$}{G}-operators of order at most two.}

\begin{proposition}\label{prop:g-groups}
The differential Galois group over $K$ of a $G$-operator of order at
most two is isomorphic to one of $1$, $\mathbb G_a$, $\mathrm{SL}_2$.
\end{proposition}

\begin{proof}
Let $A$, $\Theta$, and $\mathfrak D_\ell$ be as in Galochkin's
condition for the given operator. Choose a number field of definition
for $A$ and $\Theta$. Outside a finite set of rational primes,
$\Theta$ and $\Theta A$ have integral coefficients at every place $v$
and $\overline\Theta\ne0$. The recurrence for $\Theta^nA_n$ shows that
all these matrices have integral coefficients.
With our convention $\partial-A$ for the connection, we have
$\psi_v(\partial)=-\overline A_p$. Indeed, on the dual module
$(\partial+\overline A^{\mathsf t})^p$ has matrix
$\overline A_p^{\mathsf t}$, and $\psi_v^\vee=-\psi_v^{\mathsf t}$
\cite[(1.1.2), (5.0.4)]{Katz1970}.
Among the remaining primes, let $\Sigma$ consist of those $p$ for which
$\psi_v$ is not nilpotent at some place $v$ above $p$.
The identity $\partial^p=0$ on the rational function field in
characteristic $p$ and the Leibniz rule give
$\overline A_{n+p}=\overline A_n\overline A_p$. Thus, at such a place,
$\overline A_{mp}=(\overline A_p)^m\ne0$.
Some coefficient of $\Theta^{mp}A_{mp}$ is therefore a unit at $v$.
It follows that
$\operatorname{ord}_p\mathfrak D_\ell\ge\operatorname{ord}_p((mp)!)$
whenever $mp\le\ell$. Taking $m=\lfloor\ell/p\rfloor$ and applying
Legendre's formula and Fatou's lemma, we obtain
\[
 \sum_{p\in\Sigma}\frac{\log p}{p-1}
 \le\liminf_{\ell\to\infty}\frac{\log\mathfrak D_\ell}{\ell}<\infty.
\]
Adding the finitely many excluded primes to $\Sigma$, we may now
apply Proposition~\ref{prop:gn-groups}.
\end{proof}

\begin{corollary}\label{cor:arithmetic}
For each $i\in\mathcal I$, let $\mathcal X_i$ be a smooth irreducible
curve over $\overline{\mathbb Q}$, let $M_i$ be a module of rank at
most two over $\overline{\mathbb Q}(\mathcal X_i)$ satisfying the
arithmetic hypothesis of Proposition~\ref{prop:gn-groups}, and let
$\varphi_i:\overline{\mathbb Q}(\mathcal X_i)\hookrightarrow K$ be a
$\overline{\mathbb Q}$-embedding whose image contains a nonconstant
function. For $F_0=\overline{\mathbb Q}(\mathcal X_i)$ and
$\zeta\in F_0\setminus\overline{\mathbb Q}$, the pullback of the
system $dY/d\zeta=AY$ is the system
$Y'=(\varphi_i(\zeta))'\varphi_i(A)Y$.
If $f_i$ solves a scalar equation whose module is isomorphic to
$\varphi_i^*M_i$, then the family $(f_i)_{i\in\mathcal I}$ satisfies
the conclusions of Theorem~\ref{thm:general}.
In particular, the conclusions hold for solutions of globally nilpotent
equations of order at most two, for solutions of $G$-operators of order at most
two, and for $G$-functions of differential order at most two.
In each case one may also make nonconstant algebraic changes of variable.
\end{corollary}
\begin{proof}
The chain rule shows that the pullback is independent of the choice
of $\zeta$. Choose a nonconstant $\zeta\in F_0=\overline{\mathbb Q}(\mathcal X_i)$
and put $R=\varphi_i(\zeta)$. Since $F_0/\overline{\mathbb Q}(\zeta)$
is finite and $\mathbb C$ is algebraically closed, $R\notin\mathbb C$.
By regularity of $F_0/\overline{\mathbb Q}$, the ring
$F_{0,\mathbb C}=F_0\otimes_{\overline{\mathbb Q}(\zeta)}\mathbb C(\zeta)$
is a finite-dimensional domain over $\mathbb C(\zeta)$ and hence a
field. The map $a\otimes b(\zeta)\mapsto\varphi_i(a)b(R)$ embeds it in
$K$. Extending constants \cite[Proposition~2.3]{BHHP2021} and then
passing to the algebraic closure replaces the differential Galois
group by the identity component of its base change. Replacing the
derivation by $(R')^{-1}\partial$ leaves the group unchanged.
Proposition~\ref{prop:gn-groups} thus gives the group hypotheses of
Theorem~\ref{thm:general}. The case of $G$-operators follows from the
proof of Proposition~\ref{prop:g-groups}. For $G$-functions, we use
the theorem of D.~V. and G.~V. Chudnovsky that the minimal operator of a
nonzero $G$-function is a $G$-operator
\cite[Theorem~III]{Chudnovsky1985G}, \cite[Ch.~VIII]{DGS1994}.
\end{proof}

\section{Examples and necessity of the hypotheses}\label{sec:applications}

\subsection{Necessity of the hypotheses}

Regular singularities and rational exponents do not suffice for the
conclusion of Corollary~\ref{cor:arithmetic}, even when the Wronskian
is algebraic. On the elliptic curve $w^2=P_0(z)=z^3-z$, put
$\omega=dz/w$ and $f_n=\exp(n\int\omega)$ for $n\ge1$, choosing a
primitive near an ordinary point. Then
\[
 P_0f_n''+\tfrac12P_0'f_n'-n^2f_n=0.
\]
The equation is regular singular, with exponents $0,1/2$ at the zeros
of $P_0$ and at infinity. The Wronskian of $f_n,f_n^{-1}$ is $-2n/w$.
The function $f_1$ is transcendental over $K$. Indeed, if $f_1$
were algebraic, it would be meromorphic on a finite cover of the
compact curve. Since $df_1/f_1=\omega$ is holomorphic there, $f_1$
would have neither zeros nor poles and would be constant, contrary to
$\omega\ne0$. Thus the differential Galois group of the equation over $K$ is
$\mathbb G_m$, and the ideal of relations of the pair $(f_1,f_n)$ is
$(Y-X^n)$. For $n\ge3$ this ideal contains no nonzero polynomial of
degree at most two.

The order bound is also necessary. For $J=-\log(1-z)$ and $n\ge3$,
the functions $J,J^n$ are $G$-functions with ideal of relations
$(Y-X^n)$. The minimal order of $J^n$ is $n+1$. Indeed, on every
finite cover the translates of $J^n$ under $J\mapsto J+ck$, with $c\ne0$ fixed and $k\in\mathbb Z$,
span the space generated by $1,J,\ldots,J^n$, and
$((1-z)\partial)^{n+1}J^n=0$.

\subsection{Further examples}

\paragraph{Periods of elliptic curves.}
Let $\pi:\mathcal E\to U$ be a smooth proper family of elliptic curves
over a smooth curve, defined over a number field. The module
$H^1_{\mathrm{dR}}(\mathcal E/U)$ has rank two and is globally
nilpotent \cite[Theorem~10.0]{Katz1970}. Pairing the successive
covariant derivatives of a section over $\overline{\mathbb Q}(U)$
with a locally constant cycle gives the successive derivatives of its
period \cite[(A1.3.2)]{Katz1973}. Hence the period satisfies an
equation of order at most two whose module is globally nilpotent.
Corollary~\ref{cor:arithmetic} applies to every finite family of such
periods after algebraic changes of variable. For symplectic bases
$(\omega_1,\omega_2)$ of de Rham cohomology and $(\gamma_1,\gamma_2)$
of homology, the period matrix
$\mathbf P=(\int_{\gamma_b}\omega_a)_{a,b=1}^2$ satisfies the
Legendre relation $\det\mathbf P=2\pi\mathrm i$
\cite[(A1.3.4), Remark~A1.3.13]{Katz1973}.
If the family is nonisotrivial, its monodromy group has finite index in
$\mathrm{SL}_2(\mathbb Z)$ \cite[Corollary~4.4]{Lvovski2019}, so its
differential Galois group over $K$ is $\mathrm{SL}_2$. By
Proposition~\ref{prop:blocks}, the Legendre relation then generates
the entire ideal of relations among the entries of $\mathbf P$.

\paragraph{The example of Fres\'an, Lam, and Qin.}

Let $P(z)=(z-1)(z-2)(z-82)$ and consider the solution of
\[
 PH''+\frac{P'}2H'+\frac{z-10}{18}H=0,\qquad
 H(0)=1,\quad H'(0)=0.
\]
By \cite[Theorem~1.1.3, (1.1.2), Proposition~4.3.4
and Example~4.3.5]{FLQ2025}, $H$ is a $G$-function of order two
that cannot be expressed as a polynomial over $\overline{\mathbb Q}$
in generalized hypergeometric functions with rational parameters and
nonintegral lower parameters, even allowing prefactors and changes of
variable algebraic over $\overline{\mathbb Q}(z)$, with the changes of
variable holomorphic and vanishing at the origin. These are the
representations considered in Question~1.1.1 of that paper.

Let $H_0=H$, and let $H_1$ be the solution satisfying $H_1(0)=0$,
$H_1'(0)=1$. The uniformizing description in
\cite[Proposition~4.3.4, Example~4.3.5]{FLQ2025} gives
Zariski-dense projective monodromy. Since the Wronskian is algebraic,
the group over $K$ is $\mathrm{SL}_2$, and
\[
 K[H_0,H_1,H_0',H_1']\simeq K[\mathrm{SL}_2],\qquad
 H_0H_1'-H_0'H_1=\sqrt{\frac{P(0)}{P(z)}}.
\]
The square root is chosen to have value $1$ at the origin. The
displayed Wronskian relation generates the ideal of relations among
the four functions.

Put $h_n(z)=H(z^n)$ for $n\ge1$ and $F(z)={}_2F_1(1/2,1/2;1;z)$. The family
\begin{equation}\label{eq:flq-independent}
 \{F(z),F'(z)\}\ \cup\ \{h_n,h_n':n\ge1\}
\end{equation}
is algebraically independent over $K$.
Away from the branch points, a finite cover corresponds to a subgroup
of finite index in the fundamental group. Thus the identity component
of the Zariski closure of monodromy is preserved, and the pullback
groups are $\mathrm{SL}_2$. At each of $1,2,82$ the original equation
has exponents $0,1/2$, and $z^n$ is unramified over these points.
The origin is an ordinary point of the original equation, so
ramification of $z^n$ there introduces no monodromy. The finite points
at which the pullback has nontrivial projective monodromy are
therefore precisely $\{z:z^n\in\{1,2,82\}\}$, a set of cardinality
$3n$. These sets are distinct for different $n$. Moreover, none
contains the origin, where the equation for $F$ has nontrivial
projective monodromy. By Lemma~\ref{lem:projective-descent}, the modules
are pairwise nonisomorphic. Each chosen pair has rank two, since a
linear dependence would give a solution with logarithmic derivative
in $K$, contradicting irreducibility. Applying~\eqref{eq:rank-formula}
to each finite subfamily proves the algebraic independence
in~\eqref{eq:flq-independent}.

\section{Open questions}\label{sec:questions}

For Wolfart's problem with rational changes of variable, it remains
to describe explicitly the isomorphism classes of the pullbacks over
$K$, the corresponding additive classes in $K/\partial K$, and the
ranks of the selected solutions. The classification of algebraic
transformations of Gauss equations \cite{Vidunas2009} provides a
starting point. Its scope excludes transformations involving two
rational arguments both of degree at least two
\cite[Remark~2.2]{Vidunas2009}. Which transformations and algebraic
correspondences suffice to describe the isomorphisms between such
pullbacks?

A further question is the analogue of Wolfart's problem for
${}_3F_2$. For rational parameters and infinite primitive monodromy,
the group over $K$ of an irreducible equation is isomorphic to
$\mathrm{SO}_3$ or $\mathrm{SL}_3$ \cite[Theorem~6.5]{BH1989}.
In the $\mathrm{SL}_3$ case the algebra generated by the entries of a
normalized fundamental matrix $Y$ is isomorphic to $K[\mathrm{SL}_3]$
and is defined by the single cubic relation $\det Y=1$.
Thus the degree bound of two already fails.

In the $\mathrm{SO}_3$ case, after a gauge transformation over $K$,
the full fundamental matrix $Y=(y_{ij})_{i,j=1}^3$ can be normalized
so that the algebra of its entries is isomorphic to $K[\mathrm{SO}_3]$
and is defined by the quadratic relations $Y^{\mathsf t}Y=I$ and
$\operatorname{cof}Y=Y$, where $\operatorname{cof}Y$ denotes the
cofactor matrix. Indeed, in $K[\mathrm O_3]$ we have
$\operatorname{cof}Y-Y=(\det Y-1)Y$. Since $Y$ is invertible, the
entries on the left generate the ideal $(\det Y-1)$.
For the subalgebra generated by the upper left block
$\bigl(\begin{smallmatrix}a&b\\c&d\end{smallmatrix}\bigr)$, however,
the kernel of $K[a,b,c,d]\to K[\mathrm{SO}_3]$ is $(\Phi)$, where
\[
 \Phi=a^2+b^2+c^2+d^2-1-(ad-bc)^2.
\]
The relation $\Phi=0$ follows from orthogonality and the identity
$y_{33}=ad-bc$. The polynomial $\Phi$ is primitive over $K[a,b]$.
Over $K(a,b)$ it defines a nondegenerate conic in $c,d$, since the
matrix of its homogenization has determinant $-(1-a^2-b^2)^2$.
Hence $\Phi$ is irreducible. The projection onto $a,b,c,d$ has finite
fiber over the generic point of its image. Indeed, when $y_{13}\ne0$,
the equations $y_{13}^2=1-a^2-b^2$ and $y_{13}y_{23}=-(ac+bd)$
leave at most two choices for the first two rows, and the third row is
their cross product. The kernel therefore has height one and equals
$(\Phi)$. In particular, there are no nonzero relations of degree at
most three.

For the original choice of solutions one must determine the
subalgebras they generate. In the reducible case one must also
account for nonsplit extensions of differential modules.

\begingroup
\linespread{1.0}\selectfont

\endgroup
\end{document}